\documentclass[12pt]{amsart}

\usepackage{verbatim}
\usepackage{fullpage}
\usepackage{amsfonts}
\usepackage{enumerate}
\usepackage{graphicx}
\usepackage{amsmath, amsthm, amssymb, bbm}
\usepackage{fancybox}
\usepackage{xcolor}

\usepackage{tikz,varwidth}
\usetikzlibrary{shapes.geometric, arrows}
\tikzstyle{stop} = [rectangle, rounded corners, minimum width=3cm, minimum height=1cm,text centered,  text width=4.5cm, draw=black, fill=green!30]
\tikzstyle{no} = [rectangle, rounded corners, minimum width=3cm, minimum height=1cm,text centered,  text width=4.5cm, draw=black, fill=red!30]
\tikzstyle{kernel} = [rectangle, rounded corners, minimum width=3cm, minimum height=1cm,text centered,  text width=4.5cm, draw=black, fill=yellow!30]
\tikzstyle{io} = [trapezium, trapezium left angle=70, trapezium right angle=110, minimum width=1cm, minimum height=1cm, text width=10cm, text centered, draw=black]
\tikzstyle{process} = [rectangle, minimum width=3cm, minimum height=1cm, text centered, text width = 4.5cm, draw=black]
\tikzstyle{decision} = [diamond, draw=black, text width=6em, text badly centered, inner sep=1pt]
\tikzstyle{empty} = []
\tikzstyle{arrow} = [thick,->]

\newcommand\iprec{\mathrel{\ooalign{$\prec$\cr
 \,\raise0.85ex\hbox{\scriptsize$\circ$}\cr}}}

\renewcommand{\tilde}{\widetilde}

\newcommand{\R}{\mathbb{R}}
\newcommand{\C}{\mathbb{C}}
\newcommand{\N}{\mathbb{N}}

\newcommand{\eps}{\varepsilon}

\DeclareMathOperator{\lspan}{span}
\DeclareMathOperator{\tr}{tr}

\newcounter{Theorem}

\numberwithin{equation}{section}
\numberwithin{Theorem}{section}

\theoremstyle{plain} 
\newtheorem{thm}[Theorem]{Theorem}
\newtheorem{cor}[Theorem]{Corollary}
\newtheorem{lem}[Theorem]{Lemma}
\newtheorem{prop}[Theorem]{Proposition}

\theoremstyle{definition}
\newtheorem{defn}[Theorem]{Definition}
\newtheorem{problem}[Theorem]{Problem}

\theoremstyle{remark}
\newtheorem{remark}[Theorem]{Remark}
\newtheorem{ex}[Theorem]{Example}

\begin{document}
\title[The kernel problem for compact operators]{Diagonals of self-adjoint operators III: \\
The kernel problem for compact operators}

\begin{abstract} A characterization of the diagonals of a compact positive operator \(T\) was previously known in only two cases. Kaftal and Weiss established it when \(\ker T\) is trivial, and Loreaux and Weiss established it when \(\ker T\) is infinite-dimensional. When the kernel of $T$ is finite-dimensional, there was a gap between known necessary conditions on diagonals of $T$ and sufficient conditions. This is known as the kernel problem for compact operators. In this paper we solve the kernel problem by identifying characterization conditions for diagonals of a compact positive operator $T$ with finite-dimensional kernel. As an application we characterize diagonals of all compact self-adjoint operators.
\end{abstract}

\author{Marcin Bownik}
\author{John Jasper}

\address{Department of Mathematics, University of Oregon, Eugene, OR 97403--1222, USA}

\email{mbownik@uoregon.edu}

\address{Department of Mathematics \& Statistics, Air Force Institute of Technology, Wright--Patterson AFB, OH 45433, USA}

\email{john.jasper.6@us.af.mil}




\thanks{The first author was partially supported by NSF grant DMS-2349756. The views expressed are those of the authors and do not reflect the official guidance or position of the United States Government, the Department of Defense, the United States Air Force, or the United States Space Force.}

\maketitle


\section{Introduction}

The classical Schur-Horn theorem \cite{horn, schur} characterizes diagonals of self-adjoint (hermitian) matrices with given eigenvalues. The sufficiency direction of this theorem (Horn's part) can be reformulated as the following diagonal-to-diagonal result.

\begin{thm}\label{horn} 
Let $(d_{i})_{i=1}^{N}$ and $(d'_{i})_{i=1}^{N}$ be real sequences in nonincreasing order.
Suppose that $(d_{i})_{i=1}^{N}$ is a diagonal of an $N \times N$ hermitian matrix $T$, and $(d'_{i})_{i=1}^{N}$ is majorized by $(d_{i})_{i=1}^{N}$. That is, 
\begin{equation}\label{horn1}
\sum_{i=1}^{N}d'_i =\sum_{i=1}^{N}d_{i} \quad\text{ and }\quad \sum_{i=1}^{n}d'_{i} \leq \sum_{i=1}^{n}d_{i} \quad\text{for all } 1\le n \le N.
\end{equation}
Then, $(d'_{i})_{i=1}^{N}$ is also a diagonal of $T$. 
Conversely, if $(d_i)_{i=1}^N$ is an eigenvalue list of $T$ and $(d'_{i})_{i=1}^{N}$ is a diagonal of $T$, then \eqref{horn1} holds.
\end{thm}

The corresponding problem for infinite-dimensional Hilbert spaces, which is formulated below, has attracted considerable interest in recent years \cite{kw0,lw3}.

 \begin{problem}[Infinite-dimensional Schur-Horn problem]\label{DT}
Given a  self-adjoint operator $T$ on a separable Hilbert space $\mathcal H$,  characterize the set of all diagonals 
\[
\mathcal D(T) = \{ (\langle T e_i, e_i \rangle)_{i\in \N}: (e_i)_{i\in\N} \text { is an o.n.\ basis of } \mathcal H \} .
\]
\end{problem}

Several contributions toward Problem \ref{DT} are worth mentioning here. First, the pioneering work by Gohberg, Markus \cite{gm}, and Herrero \cite{herr}. Subsequently, Neumann \cite{neu} gave an approximate description of $\mathcal D(T)$, which was further refined by by Antezana, Massey, Ruiz, Stojanoff \cite{amrs}. More recently, a complete characterization of $\mathcal D(T)$ was found for several classes of operators including: orthogonal projections by Kadison \cite{ar,mbjj2,bsz,k1, k2,kl}, positive trace class operators (modulo the kernel) by Arveson, Kadison \cite{ak}, positive compact operators $T$ with  $\dim \ker T=0$ by Kaftal, Weiss \cite{kw}, self-adjoint operators with three-point spectrum by Jasper \cite{jj}, positive compact operators $T$ with  $\dim \ker T=\infty$ by Loreaux, Weiss \cite{lw}, self-adjoint operators with finite spectrum \cite{npt, mbjj5}, and unbounded operators with discrete spectrum by Siudeja and the authors \cite{unbound}. This list of contributions also includes an important work of M\"uller,  Tomilov \cite{mt, mt2, mt3} on non-Blaschke diagonals for non-compact operators. The Schur-Horn problem was also extensively studied in the setting of von Neumann algebras \cite{am, am2, am3, ak, rara, dfhs, ks, mr}. 
Finally, in a series of two papers \cite{mbjj7, mbjj8} the authors have shown a nearly complete characterization of $\mathcal D(T)$ for self-adjoint operators. 

In this paper we resolve Problem \ref{DT} for compact self-adjoint operators. As an important step in this process we solve the kernel problem for compact positive operators. The kernel problem asks for a characterization of the set of diagonals $\mathcal D(T)$ when $T$ is a compact positive operator with finite-dimensional kernel. The results of Kaftal, Loreaux and Weiss \cite{kw, lw} cover zero and infinite-dimensional cases.
The kernel problem concerns not only the simplest class of operators where Problem \ref{DT} remained open, but at the same time it is the key for resolving this problem in full generality. The previous work of the authors  \cite{mbjj7, mbjj8} indicates that the resolution of Problem \ref{DT} for general self-adjoint operators $T$ can be reduced to the case of operators for which description of $\mathcal D(T)$ is already known and the kernel problem for two classes of operators:
\begin{itemize}
\item
compact positive operators with finite-dimensional kernel, 
\item
Blaschke operators $T$, which contain exactly two points in the essential spectrum, say $a<b$, and the intermediate eigenvalues $(\lambda_n)_{n\in\N}$ of $T$ satisfy the Blaschke condition
\[
\sum_{n\in \N: \ a<\lambda_n<b} \min (\lambda_n -a, b-\lambda_n) <\infty.
\]
\end{itemize}

Theorem \ref{main} characterizes diagonals of compact positive operators with finite-dimensional kernel. The necessity of conditions \eqref{m1}--\eqref{m4} was shown by Loreaux and Weiss \cite{lw}.  We show that the additional condition \eqref{m5} is both necessary and sufficient for the existence of diagonals.

\begin{thm}\label{main} Let $\boldsymbol \lambda$ and $\boldsymbol d$ be two nonincreasing sequences of positive reals in $c_0$.
Suppose \(T\) is a positive compact operator with positive eigenvalues listed by \(\boldsymbol{\lambda}\) and \(\dim\ker T = 1\).

The sequence \(\boldsymbol{d}\) is a diagonal of \(T\) if and only if there exists a nonincreasing sequence \(\boldsymbol{\theta}\) such that the following five conditions hold:
\begin{align}
\label{m1}
\sum_{i=1}^\infty d_i = \sum_{i=1}^\infty  \lambda_i \qquad\text{and}\qquad
& \sum_{i=1}^{n}d_{i} \le \sum_{i=1}^{n}\lambda_{i} \quad\text{for all }n\in\N,
\\
\label{m2}0\leq \theta_{n} \leq \lambda_{n} &\qquad\text{for all }n\in \N,
\\
\label{m3}\frac{\theta_{n}}{\lambda_{n}} \to 0 &\qquad\text{as }n\to \infty,
\end{align}
\begin{align}
\label{m4}\sum_{i=1}^{n}d_{i}  \leq \sum_{i=1}^{n-1}\lambda_{i}+ \theta_{n} &\qquad\text{for all }n\in\N,
\\
\label{m5}
\sum_{n=1}^{\infty}\frac{\theta_{n}-\theta_{n+1}}{\lambda_{n}} <\infty.
\end{align}
\end{thm}

The assumption that $T$ has one-dimensional kernel is not a true limitation as it is made merely for clarity of the statement. In Section \ref{S5} we show an extension of Theorem \ref{main} to positive compact operators with finite-dimensional kernel. 

The proof of Theorem \ref{main} splits naturally into two parts: the sufficiency and the necessity directions. The proof of the sufficiency direction relies heavily on a unitary matrix introduced in the work of Kaftal and Weiss \cite{kw}. Kaftal and Weiss used this matrix to construct an example of a diagonal sequence $\boldsymbol d$ of a compact positive operator with one-dimensional kernel, which is 1-approximately majorized by the eigenvalue sequence $\boldsymbol \lambda$, that is, \eqref{m3} and \eqref{m4} hold. However, $\boldsymbol d$ is not strongly 1-majorized by $\boldsymbol \lambda$, that is, \eqref{m4} does not hold for any finitely supported sequence $\boldsymbol \theta$. This was the only known construction of such diagonal sequences residing in the gap between known necessity and sufficiency conditions. The diagonal-to-diagonal result shown by the authors \cite[Proposition 8.3]{mbjj7} implies that any sequence majorized by $\boldsymbol d$ is also a diagonal of the same compact positive operator with one-dimensional kernel. We show that all such sequences satisfy summability condition \eqref{m5}. What is more remarkable, the converse is also true. Any sequence $\boldsymbol d$ satisfying \eqref{m1}--\eqref{m5} is majorized by some sequence obtained by the Kaftal-Weiss matrix. Consequently, $\boldsymbol d$ is a diagonal of a compact positive operator with one-dimensional kernel.

To show the necessity direction we employ a codimension-one compression argument. While the necessity of \eqref{m1}--\eqref{m4} was already shown by Loreaux and Weiss \cite{lw}, the proof of the summability condition \eqref{m5} remained elusive. Using a rank-one perturbation spectral product formula due to G\'erard and Grellier \cite[Proposition 1]{gg2} we show the existence of sequence $\boldsymbol \theta$ that in addition to \eqref{m2}--\eqref{m4} also satisfies the summability condition \eqref{m5}. The desired sequence $\boldsymbol \theta$ is derived from the compression of $T$ with respect to a co-dimension one subspace, which is orthogonal to a vector in the orthonormal basis realizing \(\boldsymbol d\), chosen to have a nonzero projection onto \(\ker T\). This closes the circle and yields the desired characterization in Theorem \ref{main}. 

The extension of Theorem  \ref{main} to positive compact operators with finite-dimensional kernel does not cause significant difficulties. The result of Loreaux and Weiss \cite{lw} already shows the necessity of approximate $p$-majorization for a compact positive operator $T$ with $\dim \ker T=p \in \N$. We show that an extension of the summability condition \eqref{m5} to general $p\in \N$ is both necessary and sufficient for the existence of diagonals. We prove this by induction on the dimension $p$. Finally, using previous results of the authors \cite{mbjj7} we give a full characterization of diagonals of compact self-adjoint operators. This resolves Problem \ref{DT} for a general compact self-adjoint operator $T$.

\section{Preliminaries}\label{S2}

In this section we review results which will be used to prove the main result of the paper. We start by stating background results on diagonals of compact positive operators. To do this it is convenient to define the following variants of majorization of sequences, which were originally introduced by Loreaux and Weiss \cite{lw}.

\begin{defn}\label{majd}
Suppose that \(\boldsymbol\lambda:=(\lambda_{n})_{n=1}^{\infty}\) and \(\boldsymbol{d}:=(d_{n})_{n=1}^{\infty}\) are sequences in $c_0^+$. Let $p\in \N_{0}$. We say that:
\begin{enumerate}
\item  \(\boldsymbol\lambda\) \textit{majorizes} \(\boldsymbol{d}\), and write \(\boldsymbol{d}\prec\boldsymbol{\lambda}\), if $\sum_{i\in \N} d_i = \sum_{i\in \N} \lambda_i$ and
\begin{equation}
\sum_{i=1}^{n}d_{i}^{\downarrow} \le \sum_{i=1}^{n}\lambda_{i}^{\downarrow} \qquad\text{for all }n\in\N,
\end{equation}
\item \(\boldsymbol{\lambda}\) \textit{strongly \(p\)-majorizes} \(\boldsymbol{d}\), and we write \(\boldsymbol{d}\prec_{p}\boldsymbol{\lambda}\), if \(\boldsymbol{d}\prec\boldsymbol{\lambda}\), and 
there exists \(N\in\N\) such that
\begin{equation}
\sum_{i=1}^{n+p}d_{i}^{\downarrow} \le \sum_{i=1}^{n}\lambda_{i}^{\downarrow} \qquad\text{for all }n\ge N,
\end{equation}
\item \(\boldsymbol{\lambda}\) \textit{approximately \(p\)-majorizes} \(\boldsymbol{d}\), and we write \(\boldsymbol{d}\precsim_{p}\boldsymbol{\lambda}\), if \(\boldsymbol{d}\prec\boldsymbol{\lambda}\), and there exists a nonnegative, nonincreasing sequence \(\boldsymbol{\theta} = (\theta_{n})_{n=1}^{\infty}\) such that \(\theta_{n}/\lambda_{n}^{\downarrow} \to 0\) as \(n\to\infty\), and
\begin{equation}\label{majd3}
\sum_{i=1}^{n+p}d_{i}^{\downarrow} \le \sum_{i=1}^{n}\lambda_{i}^{\downarrow} + \theta_{n+1} \qquad\text{for all }n\in\N.
\end{equation}
\end{enumerate}
\end{defn}

Technically, the above definition of approximate \(p\)-majorization only makes sense for infinitely supported $\boldsymbol \lambda$, since  \(\theta_{n}/\lambda_{n}^{\downarrow}\) might be ill-defined for large $n$. If $\boldsymbol \lambda$ is finitely supported and \(\boldsymbol{d}\prec\boldsymbol{\lambda}\), then \(\boldsymbol{\lambda}\) \textit{strongly \(p\)-majorizes} \(\boldsymbol{d}\) for any $p\in \N$. Thus, in this case we can also declare that \(\boldsymbol{\lambda}\) \textit{approximately \(p\)-majorizes} \(\boldsymbol{d}\) for any $p\in \N_0$.

The following theorem is a compilation of the best known results on diagonals of compact positive operators due to Kaftal, Loreaux, and Weiss \cite{kw, lw}. Part (i) of Theorem \ref{kp}, which is a characterization of diagonals for operators with trivial kernel, was shown as \cite[Proposition 6.6]{kw}. The sufficiency and the necessity conditions on diagonals for operators with finite-dimensional kernel, parts (ii) and (iii), were shown in  \cite[Lemma 6.9]{kw} and \cite[Theorem 3.4]{lw}, respectively. Parts (iv) and (v), which yield a characterization of diagonals for operators with infinite-dimensional kernel, are given in \cite[Corollary 3.5]{lw}.

\begin{thm}\label{kp}
Let $T$ be a compact positive operator on $\mathcal H$ with the eigenvalue list $\boldsymbol\lambda \in c^+_0$. 
Let $\boldsymbol d \in c^+_0$, and set \(q = \#|\{i\in\N : d_{i}=0\}|\). Then, the following hold:
\begin{enumerate}
\item If $\dim \ker T =0$, then $\boldsymbol d \in \mathcal{D}(T)$ if and only if $\boldsymbol{d}\prec\boldsymbol{\lambda}$ and \(q=0\).
\item If $p=\dim \ker T \in \N$, then \(q\leq p\) and $\boldsymbol{d}\prec_{p-q}\boldsymbol{\lambda}$ implies $\boldsymbol d \in \mathcal{D}(T)$.
\item If $p=\dim \ker T \in \N$, then $\boldsymbol d \in \mathcal{D}(T)$ implies \(q\leq p\) and $\boldsymbol{d}\precsim_{p-q}\boldsymbol{\lambda}$. 
\item If $\dim \ker T =\infty$ and \(q<\infty\), then $\boldsymbol d \in \mathcal{D}(T)$ if and only if  $\boldsymbol{d}\prec_{p}\boldsymbol{\lambda}$ for all $p\in \N$.
\item If $\dim \ker T =\infty$ and \(q=\infty\), then $\boldsymbol d \in \mathcal{D}(T)$ if and only if  $\boldsymbol{d}\prec\boldsymbol{\lambda}$.
\end{enumerate}
\end{thm}

The gap between the sufficiency condition for diagonals, part (ii) of Theorem \ref{kp},  and the necessity condition, part (iii) of Theorem \ref{kp}, is known as the kernel problem for compact positive operators. In this paper we will focus on operators with one-dimensional kernel. In this case, the majorization conditions in Definition \ref{majd} can be reformulated as follows.

\begin{defn}\label{majDef}Suppose that \(\boldsymbol\lambda:=(\lambda_{n})_{n=1}^{\infty}\) and \(\boldsymbol{d}:=(d_{n})_{n=1}^{\infty}\) are nonnegative sequences with limit \(0\). Define the sequence \((\theta_{n})_{n=1}^{\infty}\) by 
\begin{equation}\label{majDef1}\sum_{n=1}^{N}d_{n}^{\downarrow} = \sum_{n=1}^{N-1}\lambda_{n}^{\downarrow} + \theta_{N}\quad\text{for each }N\in\N.\end{equation}
\begin{enumerate}
\item If \(\sum d_{i} = \sum\lambda_{i}\) and \(\theta_{n}\leq \lambda_{n}^{\downarrow}\) for all \(n\in\N\), we say that \(\boldsymbol\lambda\) \textit{majorizes} \(\boldsymbol{d}\), and write \(\boldsymbol{d}\prec\boldsymbol{\lambda}\). 
\item If \(\boldsymbol{d}\prec\boldsymbol{\lambda}\), and there exists \(N\in\N\) such that \(\theta_{n}\leq 0\) for all \(n\geq N\), then we say that \(\boldsymbol{\lambda}\) \textit{strongly \(1\)-majorizes} \(\boldsymbol{d}\), and we write \(\boldsymbol{d}\prec_{1}\boldsymbol{\lambda}\).
\item If \(\boldsymbol{d}\prec\boldsymbol{\lambda}\), and \(\limsup_{n\to\infty} \theta_{n}/\lambda_{n}^{\downarrow} \leq 0\), then we say that \(\boldsymbol{\lambda}\) \textit{approximately \(1\)-majorizes} \(\boldsymbol{d}\), and we write \(\boldsymbol{d}\precsim_{1}\boldsymbol{\lambda}\).
\end{enumerate}
\end{defn}

The following unitary matrix appeared in the work of Kaftal and Weiss \cite[Example 6.11]{kw}. They used this matrix to show that there exist diagonals of a compact positive operator with one-dimensional kernel, which do not satisfy $1$-majorization. That is, the reverse implication in part (ii) of Theorem \ref{kp} does not hold in general. In the same paper Kaftal and Weiss \cite{kw} posed an open question which sequences are diagonals of a compact positive operator with harmonic eigenvalue list $(0,1,1/2, 1/3, \ldots)$. This is one instance of the kernel problem. Kaftal and Weiss were already interested in one-dimensional kernel problem. This is the focus of this paper as well.

\begin{defn}\label{kwMatDef}
Let  $\boldsymbol a=(a_n)_{n=1}^\infty$ be a nonnegative sequence such that $a_1\in(0,1]$ and \(\sum a_{n} = 1\). Let $(b_n)_{n=1}^\infty$ be a sequence given by
\[
b_{n}= (a_{1}+a_{2}+\cdots+a_{n})^{-1} \qquad n\in \N.
\]
Define the Kaftal-Weiss matrix 
\[
U(\boldsymbol{a})=
\begin{bmatrix}
\sqrt{a_{1}} & \sqrt{a_{1}(b_{1}-b_{2})} & \sqrt{a_{1}(b_{2}-b_{3})} & \cdots & \sqrt{a_{1}(b_{n-1}-b_{n})} & \sqrt{a_{1}(b_{n}-b_{n+1})} & \cdots\\
\sqrt{a_{2}} & -\sqrt{1-a_{2}b_{2}} & \sqrt{a_{2}(b_{2}-b_{3})} & \cdots & \sqrt{a_{2}(b_{n-1}-b_{n})} & \sqrt{a_{2}(b_{n}-b_{n+1})} & \cdots\\
\sqrt{a_{3}} & 0 & -\sqrt{1-a_{3}b_{3}} & \cdots & \sqrt{a_{3}(b_{n-1}-b_{n})} & \sqrt{a_{3}(b_{n}-b_{n+1})} & \cdots\\
\vdots & \vdots & \vdots & \ddots & \vdots & \vdots & \\
\sqrt{a_{n}} & 0 & 0 & \cdots & -\sqrt{1-a_{n}b_{n}} & \sqrt{a_{n}(b_{n}-b_{n+1})} & \cdots\\
\sqrt{a_{n+1}} & 0 & 0 & \cdots & 0 & -\sqrt{1-a_{n+1}b_{n+1}} & \cdots\\
\vdots & \vdots & \vdots &  & \vdots & \ddots & \ddots
\end{bmatrix}.\]
Fix a sequence \(\boldsymbol{\lambda} = (\lambda_{i})_{i=1}^{\infty}\) such that $\lambda_1 \ge \lambda_2 \ge \ldots >0$. Let \(T\) be the diagonal operator with diagonal \((0)\oplus\boldsymbol\lambda = (0,\lambda_{1},\lambda_{2},\ldots)\). Define $\boldsymbol{\lambda}(\boldsymbol a)$ to be the diagonal of $U(\boldsymbol a) T U(\boldsymbol a)^\top$ with respect to the standard o.n. basis of $\ell^2(\N)$.

More generally (if \(a_{1}=0\)), let \(n_{0}=\min\{n : a_{n}>0\}\), and set \(\boldsymbol{a}' = (a_{n+n_{0}-1})_{n=1}^{\infty}\). Let \(T\) be the diagonal operator with diagonal \((\lambda_{1},\ldots,\lambda_{n_{0}-1},0,\lambda_{n_{0}},\ldots)\), and define \(\boldsymbol{\lambda}(\boldsymbol{a})\) to be the diagonal of \((I\oplus U(\boldsymbol{a}'))T(I\oplus U(\boldsymbol{a}'))^{\top}\), where \(I\) is an \((n_{0}-1)\times (n_{0}-1)\) identity matrix. Hence \(\boldsymbol{\lambda}(\boldsymbol{a}) = (\lambda_{1},\ldots,\lambda_{n_{0}-1})\oplus \boldsymbol{\lambda}'(\boldsymbol{a}')\), where \(\boldsymbol{\lambda}' = (\lambda_{n+n_{0}-1})_{n=1}^{\infty}\).
\end{defn}

\begin{prop}\label{LaA}
Let  $\boldsymbol a=(a_j)_{j=1}^\infty$ be a nonnegative sequence such that $a_1>0$ and \(\sum a_{j} = 1\). Then the matrix $U(\boldsymbol a)$ is unitary. 

Let \(\boldsymbol{\lambda} = (\lambda_{i})_{i=1}^{\infty}\) be such that $\lambda_1 \ge \lambda_2 \ge \ldots >0$. Let \(T\) be the diagonal operator with diagonal \((0)\oplus\boldsymbol\lambda = (0,\lambda_{1},\lambda_{2},\ldots)\). 
Let $(e_n)_{n\in \N}$ be the standard basis of $\ell^2(\N)$. Then, the terms of $\boldsymbol{\lambda}(\boldsymbol a)$ are given by
\[
\boldsymbol{\lambda}(\boldsymbol a)_{n} = \langle U(\boldsymbol a) T U(\boldsymbol a)^\top e_n, e_n \rangle 
= \begin{cases}
\displaystyle
\sum_{k=1}^{\infty}a_{1}(b_{k}-b_{k+1})\lambda_{k} & n=1,\\
\displaystyle
(1-a_{n}b_{n})\lambda_{n-1} + \sum_{k=n}^{\infty}a_{n}(b_{k}-b_{k+1})\lambda_{k} & n\ge 2.
\end{cases}
\]
\end{prop}

\begin{proof}
It can be directly verified that since \(\sum a_{j} = 1\), the matrix \(U(\boldsymbol{a})\) is unitary. 
By a direct calculation 
\[
\langle U(\boldsymbol a) T U(\boldsymbol a)^\top e_1, e_1 \rangle =
\langle  T U(\boldsymbol a)^\top e_1, U(\boldsymbol a)^\top e_1 \rangle =
\sum_{k=1}^{\infty}(U(\boldsymbol{a})_{1,k+1})^2\lambda_{k} = \sum_{k=1}^{\infty}a_{1}(b_{k}-b_{k+1})\lambda_{k}.\]
Likewise, for \(n\geq 2\)
\[
\langle U(\boldsymbol a) T U(\boldsymbol a)^\top e_n, e_n \rangle =
\sum_{k=1}^{\infty}(U(\boldsymbol{a})_{n,k+1})^2\lambda_{k} =  (1-a_{n}b_{n})\lambda_{n-1} + \sum_{k=n}^{\infty}a_{n}(b_{k}-b_{k+1})\lambda_{k}.
\qedhere\]
\end{proof}

We also need a ``diagonal-to-diagonal'' version of a theorem of Kaftal and Weiss \cite[Corollary 6.1]{kw}, which is the implication $\ \Longleftarrow\ $ in Theorem \ref{kp}(i). Proposition \ref{kwd2d} first appeared in \cite[Proposition 8.3]{mbjj7}.

\begin{prop}\label{kwd2d} Let \(\boldsymbol{\lambda} = (\lambda_{n})_{n=1}^{\infty}\) and \(\boldsymbol{d} = (d_{n})_{n=1}^{\infty}\) be positive sequences in \(c_{0}\) such that \(\boldsymbol{d}\prec\boldsymbol{\lambda}\) and \(\sum\lambda_{n} = \sum d_{n}\). If \(\boldsymbol{\lambda}\) is a diagonal of some self-adjoint operator \(T\), then \(\boldsymbol{d}\) is also a diagonal of \(T\).
\end{prop}

The main result of \cite[Theorem 10.1]{mbjj7} shows the following partial characterization of $\mathcal D(T)$ for compact self-adjoint operators.

\begin{thm}\label{comp}
Let $T$ be a compact self-adjoint operator on $\mathcal H$ with the eigenvalue list $\boldsymbol\lambda \in c_0$. Let 
$\boldsymbol d \in c_0$. Let \(\sigma_{+}\) and \(\sigma_{-}\) be the positive excess and negative excess, respectively, that is,
\[\sigma_{+} = \liminf_{n\to\infty} \sum_{i=1}^n (\lambda_i^{+ \downarrow} - d_i^{+ \downarrow})\quad\text{and}\quad \sigma_{-} = \liminf_{n\to\infty} \sum_{i=1}^n (\lambda_i^{- \downarrow} - d_i^{- \downarrow}).\]
\noindent {\rm (Necessity)} If $\boldsymbol d \in \mathcal D(T)$, then
\begin{equation}\label{p5v3}
\sigma_{+}=0 \implies \#|\{i:\lambda_{i}=0\}|\geq \#|\{i:d_{i}=0\}|
\text{\, and \,}
\#|\{i:\lambda_{i} \ge 0\}|\geq \#|\{i:d_{i} \ge0\}|,
\end{equation}
\begin{equation}\label{p6v3}
\sigma_{-}=0 \implies \#|\{i:\lambda_{i}=0\}|\geq \#|\{i:d_{i}=0\}|
\text{\, and \,}
\#|\{i:\lambda_{i} \le 0\}|\geq \#|\{i:d_{i} \le0\}|,
\end{equation}
\begin{equation}\label{p1v3}
\sum_{i=1}^n \lambda_i^{+ \downarrow} \ge 
\sum_{i=1}^n d_i^{+ \downarrow}
\qquad\text{for all }n\in \N,
\end{equation}
\begin{equation}\label{p2v3}
\sum_{i=1}^n \lambda_i^{- \downarrow} \ge 
\sum_{i=1}^n d_i^{- \downarrow}
\qquad\text{for all }n\in \N,
\end{equation}
\begin{equation}\label{p3v3}
\boldsymbol d_+ \in \ell^1
\quad \implies\quad
\sigma_{-}\geq \sigma_{+},
\end{equation}
\begin{equation}\label{p4v3}
\boldsymbol d_- \in \ell^1 
\quad \implies\quad 
\sigma_{+}\geq \sigma_{-}.
\end{equation}
\noindent {\rm (Sufficiency)} Conversely, if \eqref{p5v3}--\eqref{p4v3} hold and
\begin{equation}\label{p0v3}\sigma_{+}+\sigma_{-}>0,\end{equation}
then $\boldsymbol d \in \mathcal D(T)$. 
\end{thm}

Theorem \ref{comp} falls short of a full characterization, since it excludes  the case when both excesses \(\sigma_{+}\) and \(\sigma_{-}\) are zero. The gap between the necessary conditions and the sufficient conditions in Theorem \ref{comp} manifests itself already when either $T$ or $-T$ is a positive compact operator.

It turns out that is the only actual limitation of Theorem \ref{comp}. Indeed, as soon as one of the excesses \(\sigma_{+}\) and \(\sigma_{-}\) is zero, the operator $T$ must decouple at 0. In this case, the problem of determining whether $\boldsymbol d$ is a diagonal of $T$ reduces to the kernel problem for both the positive part and the negative part of $T$. More precisely, we have the following result \cite[Theorem 11.5]{mbjj7}.

\begin{thm}\label{comp2}
Let $\boldsymbol\lambda, \boldsymbol d \in c_0$. Let \(\sigma_{+}\) and \(\sigma_{-}\) be the positive excess and negative excess, respectively, and assume that
\begin{equation*}\sigma_{+}=0 \quad\text{or}\quad \sigma_{-}=0.\end{equation*}
Let $T$ be a compact self-adjoint operator with eigenvalue list $\boldsymbol\lambda$.
Then, $\boldsymbol d \in \mathcal D(T)$ if and only if the following conditions hold:
\begin{enumerate}[(i)]
\item there exist $z_1,z_2 \in \N \cup \{0,\infty\}$ such that 
\begin{equation*}
\#|\{i:\lambda_i=0\}| = z_1+z_2+ \#|\{i: d_i=0\}|,
\end{equation*}
\item $(d_{i})_{d_i<0} \in \mathcal D(T_1)$, where  $T_1$ is a self-adjoint operator with eigenvalue list $(\lambda_{i})_{\lambda_i<0} \oplus 0_{z_1}$ and \(0_{z_{1}}\) is the sequence consisting of \(z_{1}\) terms equal to zero,
\item $(d_{i})_{d_i>0} \in \mathcal D(T_2)$, where $T_2$ is a self-adjoint operator with eigenvalue list $(\lambda_{i})_{\lambda_i>0} \oplus 0_{z_2}$.
\end{enumerate}
\end{thm}

In light of Theorems \ref{comp} and \ref{comp2}, the kernel problem was the only remaining obstacle toward a complete characterization of diagonals of compact operators. Hence, the majority of this paper is devoted to overcoming this obstacle.


\section{The sufficient condition for diagonals of compact positive operators} \label{S3}

In this section we show an improved sufficiency condition, which generalizes part (ii) of Theorem \ref{kp}. To achieve this we show an intrinsic characterization of sequences which are majorized by diagonals obtained using Kaftal-Weiss matrices. While Theorem \ref{thetaThm} is a purely numerical result dealing solely with sequences, its proof is highly non-trivial and occupies most of the section.

Theorem \ref{aToTheta} establishes basic properties of diagonal sequence $\boldsymbol \lambda(\boldsymbol a)$ obtained using a Kaftal-Weiss matrix in terms of sequence $\boldsymbol \theta$.

\begin{thm}\label{aToTheta} Let \(\boldsymbol\lambda: = (\lambda_{n})_{n=1}^{\infty}\) be a nonincreasing positive sequence in \(c_{0}\). Suppose $\boldsymbol a = (a_j) \in \ell^\infty_+$ with \(\sum_{n=1}^{\infty}a_{n} = 1\) and \(a_{1}\in(0,1)\). Then, there exists a nonincreasing sequence \(\boldsymbol{\theta} = (\theta_{n})_{n=1}^{\infty}\), with \(0\leq \theta_{n}<\lambda_{n}\), such that
\begin{equation}\label{aToTheta1} \frac{\theta_{N}}{\lambda_{N}}\to 0,\end{equation}
\begin{equation}\label{aToTheta2} \sum_{n=1}^{N}\boldsymbol{\lambda}(\boldsymbol{a})_{n} = \sum_{n=1}^{N-1}\lambda_{n} + \theta_{N}\quad\text{for all }N\in\N\end{equation}
and
\begin{equation}\label{aToTheta3}\sum_{n=1}^{\infty}\frac{\theta_{n}-\theta_{n+1}}{\lambda_{n} - \theta_{n+1}} <\infty.\end{equation}
\end{thm}

\begin{proof} As usual, we define \(b_{n} = (a_{1}+\cdots+a_{n})^{-1}\). Define \(\boldsymbol{\theta}\) to be the unique sequence satisfying \eqref{aToTheta2}.

First, we will show that for each \(n\in\N\) we have
\[\theta_{n} = \frac{1}{b_{n}}\sum_{k=n}^{\infty}(b_{k}-b_{k+1})\lambda_{k}.\]
From \eqref{aToTheta2} and Proposition \ref{LaA} we see that
\[\theta_{1} = \boldsymbol{\lambda}(\boldsymbol{a})_{1} = a_{1}\sum_{k=1}^{\infty}(b_{k}-b_{k+1})\lambda_{k}.\]
This proves the formula for \(n=1\). Now, assuming it is true for some \(n\geq 1\), from \eqref{aToTheta2} and Proposition \ref{LaA} we have
\begin{align*}
\theta_{n+1} & = \sum_{k=1}^{n+1}\boldsymbol{\lambda}(\boldsymbol{a})_{k} - \sum_{k=1}^{n}\lambda_{k} = \boldsymbol{\lambda}(\boldsymbol{a})_{n+1}-\lambda_{n} +\sum_{k=1}^{n}\boldsymbol{\lambda}(\boldsymbol{a})_{k} - \sum_{k=1}^{n-1}\lambda_{k} = \boldsymbol{\lambda}(\boldsymbol{a})_{n+1}-\lambda_{n} + \theta_{n}\\
 & = (1-a_{n+1}b_{n+1})\lambda_{n} + a_{n+1}\sum_{k=n+1}^{\infty}(b_{k}-b_{k+1})\lambda_{k} - \lambda_{n} + \frac{1}{b_{n}}\sum_{k=n}^{\infty}(b_{k}-b_{k+1})\lambda_{k}\\
 & = -a_{n+1}b_{n+1}\lambda_{n} + a_{n+1}\sum_{k=n+1}^{\infty}(b_{k}-b_{k+1})\lambda_{k} + \frac{1}{b_{n}}\sum_{k=n+1}^{\infty}(b_{k}-b_{k+1})\lambda_{k} + \frac{1}{b_{n}}(b_{n}-b_{n+1})\lambda_{n}\\
 & =  \left(a_{n+1}+\frac{1}{b_{n}}\right)\sum_{k=n+1}^{\infty}(b_{k}-b_{k+1})\lambda_{k} + \left(\frac{1}{b_{n}}(b_{n}-b_{n+1})-a_{n+1}b_{n+1}\right)\lambda_{n}\\
 & = \frac{1}{b_{n+1}}\sum_{k=n+1}^{\infty}(b_{k}-b_{k+1})\lambda_{k} + 0\cdot\lambda_{n} = \frac{1}{b_{n+1}}\sum_{k=n+1}^{\infty}(b_{k}-b_{k+1})\lambda_{k}.
\end{align*}

Next, note that
\[\frac{\theta_{n}}{\lambda_{n}} = \frac{1}{b_{n}}\sum_{k=n}^{\infty}(b_{k}-b_{k+1})\frac{\lambda_{k}}{\lambda_{n}} \leq \frac{1}{b_{n}}\sum_{k=n}^{\infty}(b_{k}-b_{k+1}) = \frac{1}{b_{n}}(b_{n}-1) = 1-(a_{1}+\cdots+a_{n}).\]
From this we deduce that \eqref{aToTheta1} holds. Since \(a_{1}\in(0,1)\), we see that \(\theta_{n}/\lambda_{n}<1\), and hence \(0\leq \theta_{n}<\lambda_{n}\) for all \(n\in\N\). 

Observe that
\begin{align*}
\theta_{n} - \theta_{n+1} & = \left(\frac{1}{b_{n}}-\frac{1}{b_{n+1}}\right)\sum_{k=n+1}^{\infty}(b_{k}-b_{k+1})\lambda_{k} + \frac{1}{b_{n}}(b_{n}-b_{n+1})\lambda_{n}\\
 & = -a_{n+1}b_{n+1}\theta_{n+1}+a_{n+1}b_{n+1}\lambda_{n} = a_{n+1}b_{n+1}(\lambda_{n}-\theta_{n+1}).
\end{align*}
Since \(\lambda_{n}\ge \lambda_{n+1}>\theta_{n+1}\), we see that \(\boldsymbol\theta\) is nonincreasing.
Since \((b_{n})_{n=1}^{\infty}\) is bounded, and \(\boldsymbol{a}\) is summable, we have
\[\sum_{n=1}^{\infty}\frac{\theta_{n}-\theta_{n+1}}{\lambda_{n} - \theta_{n+1}} = \sum_{n=1}^{\infty}a_{n+1}b_{n+1}\leq b_{2}\sum_{n=1}^{\infty}a_{n+1}<\infty,\]
which proves \eqref{aToTheta3}.
\end{proof}

The diagonal sequence $\boldsymbol \lambda(\boldsymbol a)$ obtained using a Kaftal-Weiss matrix is not necessarily monotone. Despite this, we show that a modified sequence $\tilde{\boldsymbol \theta}$ corresponding to the decreasing rearrangement of $\boldsymbol \lambda(\boldsymbol a)$ satisfies analogous properties to Theorem \ref{aToTheta}. Despite its simplicity, the proof of Theorem \ref{thetaTilde} is highly non-trivial requiring an elaborate technical argument.

\begin{thm}\label{thetaTilde} Let \(\boldsymbol\lambda: = (\lambda_{n})_{n=1}^{\infty}\) be a nonincreasing positive sequence in \(c_{0}\). Suppose $\boldsymbol a = (a_j) \in \ell^\infty_+$ with \(\sum_{n=1}^{\infty}a_{n} = 1\) and \(a_{1}\in(0,1)\). There exists a nonincreasing sequence \(\tilde{\boldsymbol{\theta}} = (\tilde{\theta}_{n})_{n=1}^{\infty}\) with \(0\leq \tilde{\theta}_{n}<\lambda_{n}\) for all \(n\in\N\), and an integer \(N_{0}\) such that
\begin{equation}\label{thetaTilde0}\sum_{k=1}^{n}\boldsymbol{\lambda}(\boldsymbol{a})_{k}^{\downarrow} \leq \sum_{k=1}^{n-1}\lambda_{k} + \tilde{\theta}_{n}\quad\text{for all }n\geq N_{0},\end{equation}
\begin{equation}\label{thetaTilde0.2}\frac{\tilde{\theta}_{n}}{\lambda_{n}}\to 0\quad\text{as }n\to\infty,\end{equation}
and
\begin{equation}\label{thetaTilde0.1}\sum_{n=1}^{\infty}\frac{\tilde{\theta}_{n}-\tilde{\theta}_{n+1}}{\lambda_{n}-\tilde{\theta}_{n+1}}<\infty.\end{equation}
\end{thm}

\begin{proof} As usual, we define \(b_{n} = (a_{1}+\cdots+a_{n})^{-1}\). Define the sequence \(\boldsymbol{\Delta} = (\Delta_{n})_{n=1}^{\infty}\) by 
\[\Delta_{n} = \theta_{n}-\theta_{n+1},\]
where \(\boldsymbol{\theta} = (\theta_{n})_{n=1}^{\infty}\) is the sequence in Theorem \ref{aToTheta}. From Theorem \ref{aToTheta} we see that \(\boldsymbol\theta \in c_{0}\), and hence
\[\sum_{k=n}^{\infty}\Delta_{k} = \theta_{n}.\]
By \eqref{aToTheta2} we have \(\boldsymbol{\lambda}(\boldsymbol{a})_{n} = \lambda_{n-1}-\Delta_{n-1}\) for \(n\geq 2\) and \(\boldsymbol{\lambda}(\boldsymbol{a})_{1} = \theta_{1}\).
Since \(a_{1}\in(0,1)\) we see that \(0<\boldsymbol{\lambda}(\boldsymbol{a})_{1}<\lambda_{1}\). For \(n\in\N\) define
\begin{equation}\label{thetaTilde1}
\tilde{\theta}_{n} = \theta_{n}+ \sum_{k=1}^{n-1}\big(\lambda_{n} -\lambda_{k}+\Delta_{k}\big)_{+} = \theta_{n} + \sum_{k=1}^{n-1}(\lambda_{n} - \boldsymbol{\lambda}(\boldsymbol{a})_{k+1})_{+}.
\end{equation}

\begin{equation}\label{thetaTilde7}\tilde{\theta}_{n}-\tilde{\theta}_{n+1} = \sum_{k=1}^{n-1}\left[\big(\lambda_{n} -\lambda_{k}+\Delta_{k}\big)_{+} - \big(\lambda_{n+1} -\lambda_{k}+\Delta_{k}\big)_{+}\right] + \Delta_{n} - \big(\lambda_{n+1} - \lambda_{n} +\Delta_{n}\big)_{+}.\end{equation}
Since \(\lambda_{n}\geq \lambda_{n+1}\) we see that each term in the summation is nonnegative. Moreover, since \(\lambda_{n+1} - \lambda_{n} + \Delta_{n}\leq \Delta_{n}\), and \(x\mapsto x_{+}\) is nondecreasing
\begin{equation}\label{thetaTilde4}\Delta_{n}-\big(\lambda_{n+1} - \lambda_{n} + \Delta_{n}\big)_{+}\geq \Delta_{n}-\big(\Delta_{n}\big)_{+} \geq 0.\end{equation}
Hence, \(\tilde{\theta}_{n}-\tilde{\theta}_{n+1}\geq 0\), that is, \(\tilde{\boldsymbol{\theta}}\) is nonincreasing.

Fix \(N\in\N\) and for \(1\leq m\leq N\) define
\[h_{m} = \lambda_{N} - \theta_{N} - \sum_{k=m}^{N-1}(\lambda_{N} - \boldsymbol{\lambda}(\boldsymbol{a})_{k+1})_{+}.\]
Note
\[h_{m-1} = h_{m} - (\lambda_{N} - \boldsymbol{\lambda}(\boldsymbol{a})_{m})_{+}.\]
Note that \(h_{N} = \lambda_{N}-\theta_{N}> 0\), and by \eqref{thetaTilde1} we have \(h_{1} = \lambda_{N} - \tilde{\theta}_{N}\). We will use induction to show that \(h_{m}>0\) and \(h_{m}\geq (\lambda_{N} - \theta_{m})_{+}\) for \(m=N,N-1,\ldots,1\). We have already established the base case of \(m=N\), so suppose that \(h_{m}>0\) and \(h_{m}\geq (\lambda_{N} - \theta_{m})_{+}\) for some \(1< m\leq N\). Observe that if \((\lambda_{N} - \boldsymbol{\lambda}(\boldsymbol{a})_{m})_{+} = 0\), then \(h_{m-1} = h_{m}>0\). Moreover, since \(\boldsymbol{\theta}\) is nonincreasing, we also have \(h_{m-1} = h_{m}\geq (\lambda_{N}-\theta_{m})_{+}\geq (\lambda_{N}-\theta_{m-1})_{+}\).

Alternatively, suppose that \(\lambda_{N}>\boldsymbol{\lambda}(\boldsymbol{a})_{m}\). Since \(\boldsymbol{\lambda}(\boldsymbol{a})_{m} = \lambda_{m-1}-\theta_{m-1}+\theta_{m}\), we see that \(\lambda_{N}-\theta_{m}>\lambda_{m-1}-\theta_{m-1}>0\). Using the second inductive hypothesis we have
\begin{align*}
h_{m-1} & \geq (\lambda_{N}-\theta_{m})_{+} - (\lambda_{N} - \boldsymbol{\lambda}(\boldsymbol{a})_{m})_{+} = (\lambda_{N}-\theta_{m}) - (\lambda_{N} - \boldsymbol{\lambda}(\boldsymbol{a})_{m}) = \boldsymbol{\lambda}(\boldsymbol{a})_{m} - \theta_{m}\\
 & = \lambda_{m-1}-\theta_{m-1}.
\end{align*}
 By Theorem \ref{aToTheta} the last expression is positive, hence \(h_{m-1}>0\). The monotonicity of \(\boldsymbol{\lambda}\) implies \(h_{m-1}\geq \lambda_{N}-\theta_{m-1}\). Putting these two inequalities together we have \(h_{m-1}\geq (\lambda_{N}-\theta_{m-1})_{+}.\) This completes the inductive step, and thus \(h_{1} = \lambda_{N}-\tilde{\theta}_{N}>0\). Since \(N\) was arbitrary, and clearly \(\tilde{\boldsymbol{\theta}}\) is nonnegative, we have \(0\leq \tilde{\theta}_{N}<\lambda_{N}\) for all \(N\in\N\).

Let \(N_{0}\in\N\) be large enough that \(\boldsymbol{\lambda}(\boldsymbol{a})_{1}\) shows up in the first \(N_{0}\) terms of the decreasing rearrangement, that is,  \(\boldsymbol{\lambda}(\boldsymbol{a})_{N_{0}}^{\downarrow}\leq \boldsymbol{\lambda}(\boldsymbol{a})_{1}\). Fix \(n\geq N_{0}\). Let \(B\subset \{2,3,\ldots\}\) be the set of cardinality \(n-1\) such that
\[\boldsymbol{\lambda}(\boldsymbol{a})_{1} + \sum_{k\in B} \boldsymbol{\lambda}(\boldsymbol{a})_{k} = \sum_{k=1}^{n}\boldsymbol{\lambda}(\boldsymbol{a})_{k}^{\downarrow}.\]
Thus
\begin{align*}
\sum_{k=1}^{n}\boldsymbol{\lambda}(\boldsymbol{a})_{k}^{\downarrow} - \sum_{k=1}^{n-1}\lambda_{k} &  = \boldsymbol{\lambda}(\boldsymbol{a})_{1} + \sum_{k\in B} \boldsymbol{\lambda}(\boldsymbol{a})_{k} - \sum_{k=1}^{n-1}\lambda_{k}\\
 & = \theta_{n} + \sum_{k=1}^{n-1}(\lambda_{k}-\boldsymbol{\lambda}(\boldsymbol{a})_{k+1}) + \sum_{k\in B} \boldsymbol{\lambda}(\boldsymbol{a})_{k} - \sum_{k=1}^{n-1}\lambda_{k}\\
 & = \theta_{n} + \sum_{k\in B}\boldsymbol{\lambda}(\boldsymbol{a})_{k} - \sum_{k=2}^{n}\boldsymbol{\lambda}(\boldsymbol{a})_{k}.
\end{align*}
Set \(I = \{2,3,\ldots,n\}\), then we have
\[\sum_{k=1}^{n}\boldsymbol{\lambda}(\boldsymbol{a})_{k}^{\downarrow} - \sum_{k=1}^{n-1}\lambda_{k} = \theta_{n} + \sum_{k\in B\setminus I}\boldsymbol{\lambda}(\boldsymbol{a})_{k} - \sum_{k\in I\setminus B}\boldsymbol{\lambda}(\boldsymbol{a})_{k}.\]
For \(k\in B\setminus I\) we have \(k> n\), and hence \(\boldsymbol{\lambda}(\boldsymbol{a})_{k}= \lambda_{k-1}-\Delta_{k-1}\leq \lambda_{n}\). Since \(I\setminus B\) and \(B\setminus I\) have the same cardinality, we have
\[\sum_{k=1}^{n}\boldsymbol{\lambda}(\boldsymbol{a})_{k}^{\downarrow} - \sum_{k=1}^{n-1}\lambda_{k} \leq \theta_{n} + \sum_{k\in I\setminus B}(\lambda_{n}-\boldsymbol{\lambda}(\boldsymbol{a})_{k})\leq \theta_{n} + \sum_{k\in I\setminus B}(\lambda_{n}-\boldsymbol{\lambda}(\boldsymbol{a})_{k})_{+}\leq \theta_{n} + \sum_{k=2}^{n}(\lambda_{n}-\boldsymbol{\lambda}(\boldsymbol{a})_{k})_{+}.\]
Since the final expression is exactly \(\tilde{\theta}_{n}\), this proves \eqref{thetaTilde0}.

By \eqref{aToTheta3} we see that \((\theta_{n}-\theta_{n+1})/\lambda_{n}\) is summable. Let \(\eps\in(0,1/2)\) be given, and select \(K\) large enough that 
\[\sum_{n=K}^{\infty}\frac{\theta_{n}-\theta_{n+1}}{\lambda_{n}}<\eps.\]
In particular, we see that \((\theta_{k}-\theta_{k+1})/\lambda_{k}< 1/2\) for all \(k\geq K\). Since \(\lambda_{n}\to 0\), for sufficiently large \(N\), and \(1\leq k< K\) we have \(\lambda_{N}<\boldsymbol{\lambda}(\boldsymbol{a})_{k+1}\), and hence
\begin{equation}\label{thetaTilde2}\sum_{k=1}^{N}(\lambda_{N} - \boldsymbol{\lambda}(\boldsymbol{a})_{k+1})_{+} = \sum_{k=K}^{N}(\lambda_{N} - \boldsymbol{\lambda}(\boldsymbol{a})_{k+1})_{+}.\end{equation}
Consider \(k\) satisfying \(K\leq k\leq N\) and \((\lambda_{N}-\boldsymbol{\lambda}(\boldsymbol{a})_{k+1})_{+}>0\). It follows that
\begin{equation}\label{thetaTilde3}\lambda_{N}>\boldsymbol{\lambda}(\boldsymbol{a})_{k+1} = \lambda_{k} - \theta_{k} + \theta_{k+1} = \left(1-\frac{\theta_{k}-\theta_{k+1}}{\lambda_{k}}\right)\lambda_{k}\geq \frac{1}{2}\lambda_{k}.\end{equation}
Thus, we have
\[\frac{(\lambda_{N}-\boldsymbol{\lambda}(\boldsymbol{a})_{k+1})_{+}}{\lambda_{N}} = \frac{\lambda_{N}-\boldsymbol{\lambda}(\boldsymbol{a})_{k+1}}{\lambda_{N}}\leq \frac{\lambda_{k}-\boldsymbol{\lambda}(\boldsymbol{a})_{k+1}}{\lambda_{N}} = \frac{\theta_{k}-\theta_{k+1}}{\lambda_{N}} \leq 2 \frac{\theta_{k}-\theta_{k+1}}{\lambda_{k}}.\]
Hence, this inequality holds for all \(k\) between \(K\) and \(N\). Combining this inequality with \eqref{thetaTilde2} yields
\[\sum_{k=1}^{N}\frac{(\lambda_{N}-\boldsymbol{\lambda}(\boldsymbol{a})_{k+1})_{+}}{\lambda_{N}} = \sum_{k=K}^{N}\frac{(\lambda_{N}-\boldsymbol{\lambda}(\boldsymbol{a})_{k+1})_{+}}{\lambda_{N}} \leq 2\sum_{k=K}^{N}\frac{\theta_{k}-\theta_{k+1}}{\lambda_{k}}\leq 2\sum_{k=K}^{\infty}\frac{\theta_{k}-\theta_{k+1}}{\lambda_{k}}<2\eps.\]
Together with \eqref{aToTheta1} and the definition of \(\tilde{\boldsymbol{\theta}}\), we conclude that \(\tilde{\theta}_{n}/\lambda_{n}\to 0\).

Using \eqref{thetaTilde4} we have
\[0\leq \Delta_{n} - (\lambda_{n+1}-\lambda_{n}+\Delta_{n})_{+}\leq \Delta_{n} = \theta_{n}-\theta_{n+1}.\]
By \eqref{aToTheta3} we deduce that
\begin{equation}\label{thetaTilde5}\sum_{n=1}^{\infty}\frac{\Delta_{n} - (\lambda_{n+1}-\lambda_{n}+\Delta_{n})_{+}}{\lambda_{n}}<\infty.\end{equation}
By Fubini, since all the terms are nonnegative, we have
\begin{equation}\label{thetaTilde6}\begin{split}
\sum_{n=1}^{\infty}\frac{1}{\lambda_{n}}\sum_{k=1}^{n-1} & \left[\big(\lambda_{n} -\lambda_{k}+\Delta_{k}\big)_{+} - \big(\lambda_{n+1} -\lambda_{k}+\Delta_{k}\big)_{+}\right]\\
 & = \sum_{k=1}^{\infty}\sum_{n=k+1}^{\infty}\frac{\big(\lambda_{n} -\lambda_{k}+\Delta_{k}\big)_{+} - \big(\lambda_{n+1} -\lambda_{k}+\Delta_{k}\big)_{+}}{\lambda_{n}}.\end{split}\end{equation}
Fix \(k\) and consider the inner summation above. If the \(n\)th term is nonzero, then we have \(\lambda_{n}>\lambda_{k} - \Delta_{k} = \boldsymbol{\lambda}(\boldsymbol{a})_{k+1}\), and hence
\begin{align*}
 & \sum_{n=k+1}^{\infty}\frac{\big(\lambda_{n} -\lambda_{k}+\Delta_{k}\big)_{+} - \big(\lambda_{n+1} -\lambda_{k}+\Delta_{k}\big)_{+}}{\lambda_{n}} \\
 & \quad \leq \frac{1}{\boldsymbol{\lambda}(\boldsymbol{a})_{k+1}}\sum_{n=k+1}^{\infty}\left[\big(\lambda_{n} -\lambda_{k}+\Delta_{k}\big)_{+} - \big(\lambda_{n+1} -\lambda_{k}+\Delta_{k}\big)_{+}\right] \leq \frac{1}{\boldsymbol{\lambda}(\boldsymbol{a})_{k+1}}(\Delta_{k})_{+} = \frac{\theta_{k} - \theta_{k+1}}{\boldsymbol{\lambda}(\boldsymbol{a})_{k+1}} & 
\end{align*}
By \eqref{aToTheta3}, for \(k\) large enough we have \((\theta_{k}-\theta_{k+1})/\lambda_{k}<1/2\), and hence \(\boldsymbol{\lambda}(\boldsymbol{a})_{k+1} = \lambda_{k} - (\theta_{k}-\theta_{k+1})> \frac{1}{2}\lambda_{k}\), and thus
\[\frac{\theta_{k} - \theta_{k+1}}{\boldsymbol{\lambda}(\boldsymbol{a})_{k+1}} \leq 2\frac{\theta_{k} - \theta_{k+1}}{\lambda_{k}}.\]
Since the sequence on the right is summable, so is the sequence on the left. Thus, we deduce that the series in \eqref{thetaTilde6} are finite. Putting this together with \eqref{thetaTilde5}, we deduce from \eqref{thetaTilde7} that
\[\sum_{n=1}^{\infty}\frac{\tilde{\theta}_{n} -\tilde{\theta}_{n+1}}{\lambda_{n}}<\infty.\]
Finally, since \(\tilde{\theta}_{n}/\lambda_{n}\to 0\), we see that \eqref{thetaTilde0.1} also holds.
\end{proof}

The following corollary strengthens the conclusion \eqref{thetaTilde0} in Theorem \ref{thetaTilde} to hold for all \(n\in \N\), but at the expense that \(\theta_{n}\) could be equal to \(\lambda_{n}\). However, the conclusion that \(\theta_{n}/\lambda_{n}\to 0\) shows that this equality occurs for only finitely many \(n\). Since this could cause some of the terms in the sum in \eqref{thetaTilde0.1} to be undefined, we replace this with the sum in \eqref{tildeCor0.1}, since both either converge or both diverge.

\begin{cor}\label{tildeCor} Let \(\boldsymbol\lambda: = (\lambda_{n})_{n=1}^{\infty}\) be a nonincreasing positive sequence in \(c_{0}\). Suppose $\boldsymbol a = (a_j)$ is a sequence in \([0,1)\) with \(\sum_{n=1}^{\infty}a_{n} = 1\). There exists a nonincreasing sequence \(\boldsymbol{\theta} = (\theta_{n})_{n=1}^{\infty}\) with \(0\leq \theta_{n}\leq\lambda_{n}\) for all \(n\in\N\), 
\begin{equation}\label{tildeCor0}\sum_{k=1}^{n}\boldsymbol{\lambda}(\boldsymbol{a})_{k}^{\downarrow} \leq \sum_{k=1}^{n-1}\lambda_{k} + \theta_{n}\quad\text{for all }n\in\N,\end{equation}
\[\frac{\theta_{n}}{\lambda_{n}}\to 0\quad\text{as }n\to\infty,\]
and
\begin{equation}\label{tildeCor0.1}\sum_{n=1}^{\infty}\frac{\theta_{n}-\theta_{n+1}}{\lambda_{n}}<\infty.\end{equation}
\end{cor}

\begin{proof} First, suppose that \(a_{1}>0\). From Theorem \ref{thetaTilde} we have a nonincreasing sequence \(\tilde{\boldsymbol{\theta}}\) and \(N_{0}\in\N\) such that \(0\leq\tilde{\theta}_{n}\leq\lambda_{n}\), and \eqref{thetaTilde0}, \eqref{thetaTilde0.2}, and \eqref{thetaTilde0.1} hold. Define \(\theta_{n} = \lambda_{n}\) for \(n\leq N_{0}\) and \(\theta_{n} = \tilde{\theta}_{n}\) for \(n>N_{0}\). Since \(\boldsymbol{\lambda}(\boldsymbol{a})\) is a diagonal of the self-adjoint operator with eigenvalue list \(0\oplus\boldsymbol{\lambda}\), by Schur's theorem we have \(\boldsymbol{\lambda}(\boldsymbol{a})\prec \boldsymbol{\lambda}\). From this we deduce that \eqref{tildeCor0} holds, while the other conclusions are clear.

For the general case, let \(n_{0} = \min\{n : a_{n}> 0\}\). Define \(\boldsymbol{\lambda}' = (\lambda_{n+n_{0}-1})_{n=1}^{\infty}\) and \(\boldsymbol{a}' = (a_{n+n_{0}-1})_{n=1}^{\infty}\). Again, by Schur's theorem every entry in \(\boldsymbol{\lambda}'(\boldsymbol{a}')\) is \(\leq \lambda_{n_{0}}\), and hence
\[\boldsymbol{\lambda}(\boldsymbol{a})^{\downarrow} = (\lambda_{1},\ldots,\lambda_{n_{0}-1})\oplus \boldsymbol{\lambda}'(\boldsymbol{a}')^{\downarrow}.\]
Applying the argument in the previous paragraph to \(\boldsymbol{\lambda}'\) and \(\boldsymbol{a}'\) we obtain a nonincreasing sequence \(\theta_{n_{0}},\theta_{n_{0}+1},\ldots\). Setting \(\theta_{n} = \lambda_{n}\) for \(n< n_{0}\) gives the desired sequence.
\end{proof}

The following theorem provides a crucial step in proving the converse of Corollary \ref{tildeCor}.

\begin{thm}\label{decEpsLam} Let \(\boldsymbol\lambda: = (\lambda_{n})_{n=1}^{\infty}\) be a nonincreasing positive sequence in \(c_{0}\). Suppose that \({\boldsymbol{\theta}} = ({\theta}_{n})_{n=1}^{\infty}\)  is a nonincreasing sequence with \(0\leq \theta_{n}<\lambda_{n}\) for all \(n\in\N\).
Let \(\boldsymbol{d} = (d_{n})_{n=1}^{\infty}\) be the unique sequence which satisfies
\[\sum_{n=1}^{N} d_{n} = \sum_{n=1}^{N-1}\lambda_{n} + \theta_{N}\quad\text{for all }N\in\N.\]
Let \(T\) be a self-adjoint operator with eigenvalue list \((0)\oplus \boldsymbol\lambda = (0,\lambda_{1},\lambda_{2},\ldots)\).
If the sequence \((q_{n})_{n=0}^{\infty}\) given by \(q_{0}=1\) and for \(n\geq 1\)
\[q_{n} = \frac{\theta_{n} - \theta_{n+1}}{\lambda_{n} - \theta_{n+1}}\]
is summable, then \(\boldsymbol{d} = \boldsymbol{\lambda}(\boldsymbol{a})\) where
\[ a_{n} = q_{n-1}\prod_{j=n}^{\infty}(1-q_{j}),\]
and thus \(\boldsymbol d\) is a diagonal of \(T\). 
\end{thm}

\begin{proof} If $\theta_n=0$ for all $n\in \N$, then $a_1=1$ and $a_n=0$ for $n\ge 2$. Then, $\boldsymbol{\lambda}(\boldsymbol{a})=(0,\lambda_1,\lambda_2,\ldots) =\boldsymbol d$. Hence, we can assume that $\theta_1>0$.

First, note that $\theta_{n}<\lambda_{n}$ implies that \(q_{n}\) is well-defined. Moreover
\[0 \leq q_n=\frac{\theta_{n} - \theta_{n+1}}{\lambda_{n} - \theta_{n+1}}< \frac{\lambda_{n} - \theta_{n+1}}{\lambda_{n} - \theta_{n+1}} = 1\]
and hence \(q_{n}\in[0,1)\) for each \(n\in\N\). Together with the summability of the \(q_{n}\)'s, we conclude that each \(a_{n}\) is a well-defined number in \([0,1)\). In particular, \(a_{1}>0\).
For \(n\geq 2\) we can rewrite
\begin{equation}\label{bn-1}
\quad a_{n} = a_{1}q_{n-1}\prod_{j=1}^{n-1}\frac{1}{1-q_{j}}.
\end{equation}
Observe that if we define
\[c_{n} = \sum_{i=1}^{n}q_{i-1}\prod_{j=i}^{n-1}(1-q_{j}),\]
then the sequence satisfies
\[c_{n+1} = (1-q_{n})c_{n}+q_{n}.\]
Since \(c_{1} = q_{0} = 1\), we conclude that \(c_{n}=1\) for all \(n\). Using this we compute
\begin{equation}\label{bn}\begin{split}
b_{n}^{-1} & := a_{1}+a_{2}+\cdots+a_{n} = \sum_{i=1}^{n}a_{1}q_{i-1}\prod_{j=1}^{i-1}\frac{1}{1-q_{j}} = \left(a_{1}\prod_{j=1}^{n-1}\frac{1}{1-q_{j}}\right)\sum_{i=1}^{n}q_{i-1}\prod_{j=i}^{n-1}(1-q_{j})\\
 & = \left(a_{1}\prod_{j=1}^{n-1}\frac{1}{1-q_{j}}\right) c_{n} = a_{1}\prod_{j=1}^{n-1}\frac{1}{1-q_{j}}
\end{split}\end{equation}
In particular, we note that \(\sum_{i=1}^{\infty}a_{i} = 1\).

To complete the proof we must show that \(\boldsymbol d = \boldsymbol{\lambda}(\boldsymbol{a})\). This will be a consequence of the following two claims.\bigskip

\textbf{Claim 1.} For each \(n\in\N\)
\[\theta_{n} = \sum_{k=n}^{\infty}q_{k}\lambda_{k}\prod_{j=n}^{k-1}(1-q_{j}).\]\bigskip

First, by the definition of \(q_{n}\), for any \(n\in\N\)
\begin{equation*}
q_{n}\lambda_{n} + (1-q_{n})\theta_{n+1} = \theta_{n}.
\end{equation*}
For positive integers \(n\leq N\) we have
\begin{align*}
\sum_{k=n}^{N}&q_{k}\lambda_{k}\prod_{j=n}^{k-1}(1-q_{j}) + \theta_{N+1}\prod_{j=n}^{N}(1-q_{j})\\
 & = \sum_{k=n}^{N}q_{k}\lambda_{k}\prod_{j=n}^{k-1}(1-q_{j}) + \big(q_{N+1}\lambda_{N+1} + (1-q_{N+1})\theta_{N+2}\big)\prod_{j=n}^{N}(1-q_{j})\\
 & = \sum_{k=n}^{N+1}q_{k}\lambda_{k}\prod_{j=n}^{k-1}(1-q_{j}) + \theta_{N+2}\prod_{j=n}^{N+1}(1-q_{j}).
\end{align*}
Since the above expression does not depend on \(N\), and it equals \(\theta_{n}\) when \(N=n\), we see
\[\sum_{k=n}^{N}q_{k}\lambda_{k}\prod_{j=n}^{k-1}(1-q_{j}) + \theta_{N+1}\prod_{j=n}^{N}(1-q_{j}) = \theta_{n}\quad\text{for all }N\geq n.\]
Since \(\theta_{N+1}\to0\) as \(N\to\infty\), and \(\prod_{j=n}^{N}(1-q_{j})\in (0,1]\) for all \(N\), we deduce that
\[\sum_{k=n}^{\infty}q_{k}\lambda_{k}\prod_{j=n}^{k-1}(1-q_{j}) = \theta_{n}.\]
This completes the proof of Claim 1.\bigskip

\textbf{Claim 2.} We have
\[\sum_{k=1}^{\infty}a_{1}(b_{k}-b_{k+1})\lambda_{k} = d_{1},\]
and for \(n\geq 2\)
\begin{equation}\label{ds0}(1-a_{n}b_{n})\lambda_{n-1} + \sum_{k=n}^{\infty}a_{n}(b_{k}-b_{k+1})\lambda_{k} = d_{n}.\end{equation}\bigskip

Using \eqref{bn-1} and \eqref{bn}, for \(k\geq n\) we have
\begin{align*}
a_{n}(b_{k}-b_{k+1}) & = a_{1}q_{n-1}\prod_{j=1}^{n-1}\frac{1}{1-q_{j}}\left(\frac{1}{a_{1}}\prod_{j=1}^{k-1}(1-q_{j}) - \frac{1}{a_{1}}\prod_{j=1}^{k}(1-q_{j})\right)\\
 & = q_{n-1}\prod_{j=1}^{n-1}\frac{1}{1-q_{j}}\cdot q_{k}\prod_{j=1}^{k-1}(1-q_{j}) = q_{n-1}q_{k}\prod_{j=n}^{k-1}(1-q_{j}).
\end{align*}
Multiplying by \(\lambda_{k}\), summing over \(k\geq n\), and applying Claim 1, we have
\[\sum_{k=n}^{\infty}a_{n}(b_{k}-b_{k+1})\lambda_{k} = q_{n-1}\sum_{k=n}^{\infty}q_{k}\lambda_{k}\prod_{j=n}^{k-1}(1-q_{j}) = q_{n-1}\theta_{n}.\]
Note that this gives the first part of the claim when \(n=1\).

Combining \eqref{bn-1} and \eqref{bn} we see that \(a_{n}b_{n} = q_{n-1}\) for all \(n\in\N\). Using these facts followed by the definitions of \(q_{n-1}\) and \(d_{n}\) for \(n\geq 2\) we have 
\begin{align*}
 (1-&a_{n}b_{n})\lambda_{n-1} + \sum_{k=n}^{\infty}a_{n}(b_{k}-b_{k+1})\lambda_{k}\\
 & = \lambda_{n-1} - a_{n}b_{n}\lambda_{n-1} + q_{n-1}\theta_{n} = \lambda_{n-1} - q_{n-1}\lambda_{n-1} + q_{n-1}\theta_{n} = \lambda_{n-1}-\theta_{n-1}+\theta_{n} = d_{n}.
\end{align*}
This completes the proof of Claim 2.

Combining Proposition \ref{LaA} with Claim 2 shows that \(\boldsymbol{d} = \boldsymbol{\lambda}(\boldsymbol{a})\).
\end{proof}

Theorem \ref{thetaThm} is a culmination of our efforts. It gives an intrinsic characterization of sequences which are majorized by diagonals $\boldsymbol{\lambda}(\boldsymbol{a})$ obtained using Kaftal-Weiss matrices.

\begin{thm}\label{thetaThm} Let \(\boldsymbol\lambda: = (\lambda_{n})_{n=1}^{\infty}\) and \(\boldsymbol{d} = (d_{n})_{n=1}^{\infty}\)  be nonincreasing positive sequences in \(c_{0}\) such that \(\boldsymbol{d}\prec\boldsymbol{\lambda}\) and \(\sum\lambda_{n} = \sum d_{n}\). There exists a sequence $\boldsymbol a = (a_j)$ in \([0,1)\) with \(\sum_{n=1}^{\infty}a_{n} = 1\) such that
\[\boldsymbol{d}\prec \boldsymbol{\lambda}(\boldsymbol{a}),\]
if and only if there exists a nonincreasing sequence \(\boldsymbol{\theta} = (\theta_{n})_{n=1}^{\infty}\), with \(0\leq \theta_{n}\leq\lambda_{n}\), such that
\begin{equation}\label{thetaThm1} \frac{\theta_{N}}{\lambda_{N}}\to 0,\end{equation}
\begin{equation}\label{thetaThm2}\sum_{n=1}^{N}d_{n}\leq \sum_{n=1}^{N-1}\lambda_{n} + \theta_{N}\quad\text{for all }N\in\N\end{equation}
and
\begin{equation}\label{thetaThm3}\sum_{n=1}^{\infty}\frac{\theta_{n}-\theta_{n+1}}{\lambda_{n}} <\infty.\end{equation}

\end{thm}

\begin{proof} First, we suppose that there exists a sequence $\boldsymbol a = (a_j)$ in \([0,1)\) with \(\sum_{n=1}^{\infty}a_{n} = 1\) such that \(\boldsymbol{d}\prec \boldsymbol{\lambda}(\boldsymbol{a})\). Now, Corollary \ref{tildeCor} immediately gives us a nonincreasing sequence \(\boldsymbol{\theta}\) such that \(0\leq \theta_{n}\leq \lambda_{n}\) for all \(n\), and \eqref{thetaThm1} and \eqref{thetaThm3} each hold. Moreover, from \eqref{tildeCor0} and the assumption that \(\boldsymbol{d}\prec \boldsymbol{\lambda}(\boldsymbol{a})\), we obtain \eqref{thetaThm2}.

Next, suppose that there exists a nonincreasing sequence \(\boldsymbol{\theta} = (\theta_{n})_{n=1}^{\infty}\), with \(0\leq \theta_{n}\leq \lambda_{n}\) such that \eqref{thetaThm1}, \eqref{thetaThm2}, and \eqref{thetaThm3} hold.

\noindent{\textbf{Case 1.}} Suppose \(\sum_{k=1}^{n}d_{k}<\sum_{k=1}^{n}\lambda_{k}\) for all \(n\in\N\). By \eqref{thetaThm1} there exists \(N_{0}\) such that \(\theta_{n}<\lambda_{n}\) for \(n\geq N_{0}\). 

Define the sequence \(\hat{\boldsymbol{\theta}}\) by setting \(\hat{\theta}_{N}=\theta_{N}\) for \(N>N_{0}\), and for \(N\leq N_{0}\) set
\[\hat{\theta}_{N} = \max\left\{\theta_{N_{0}},\sum_{k=1}^{n}d_{k} - \sum_{k=1}^{n-1}\lambda_{k} : N\leq n\leq N_{0}\right\}.\]
Clearly \((\hat{\theta}_{n})_{n=1}^{N_{0}}\) is nonincreasing. Moreover, \(\hat{\theta}_{N_{0}} = \theta_{N_{0}}\), and hence \(\hat{\boldsymbol{\theta}}\) is nonincreasing. Fix \(N\leq N_{0}\). Since \(\theta_{N_{0}}<\lambda_{N_{0}}\leq\lambda_{N}\), and 
\[\sum_{k=1}^{n}d_{k} - \sum_{k=1}^{n-1}\lambda_{k}<\lambda_{n}\leq \lambda_{N}\quad\text{for }n\geq N,\]
we deduce that \(\hat{\theta}_{N}<\lambda_{N}\), and hence \(\hat{\theta}_{N}<\lambda_{N}\) for all \(N\). Note that all three conditions \eqref{thetaThm1}, \eqref{thetaThm2}, and \eqref{thetaThm3} hold with \(\boldsymbol{\theta}\) replaced with \(\hat{\boldsymbol{\theta}}\). The first and third hold since \(\boldsymbol{\theta}\) and \(\hat{\boldsymbol{\theta}}\) agree after finitely many terms, and the second holds by the definition of \(\hat{\boldsymbol{\theta}}\). 

Define \(\eps_{n} = \hat{\theta}_{n}/\lambda_{n}\) for all \(n\in\N\). Note that \eqref{thetaThm3} implies that the sequence \((q_{n})_{n=1}^{\infty}\) in Theorem \ref{decEpsLam} is summable. Since \((\eps_{n}\lambda_{n})_{n=1}^{\infty}\) is nonincreasing, by Theorem \ref{decEpsLam} there is a sequence \(\boldsymbol{a}\) such that the sequence \((\tilde{d}_{n})_{n=1}^{\infty}:=\boldsymbol{\lambda}(\boldsymbol{a})\) satisfies
\[\sum_{n=1}^{N}\tilde{d}_{n} = \sum_{n=1}^{N-1}\lambda_{n} + \eps_{N}\lambda_{N}\quad\text{for all }N\in\N.\]
Thus, for each \(N\in\N\) we have
\[\sum_{n=1}^{N}d_{n}\leq \sum_{n=1}^{N-1}\lambda_{n} + \hat{\theta}_{N} = \sum_{n=1}^{N-1}\lambda_{n} + \eps_{N}\lambda_{N} = \sum_{n=1}^{N}\tilde{d}_{n}\leq \sum_{n=1}^{N}\tilde{d}_{n}^{\downarrow}\]
that is, \(\boldsymbol{d}\prec\boldsymbol{\lambda}(\boldsymbol{a})\).

\noindent{\textbf{Case 2.}} Let \(n_{0}\) be the largest integer such that \(\sum_{k=1}^{n_{0}}d_{k}=\sum_{k=1}^{n_{0}}\lambda_{k}\). Define the sequences \(\boldsymbol{d}'\) and \(\boldsymbol{\lambda}'\) by removing the first \(n_{0}\) terms from each. We apply the argument in Case 1 to see that there exists \(\boldsymbol{a}'\) such that \(\boldsymbol{d}'\prec \boldsymbol{\lambda}'(\boldsymbol{a}')\). Form the sequence \(\boldsymbol{a}\) by appending \(n_{0}\) zeros to the beginning of \(\boldsymbol{a}'\). We now see that \(\boldsymbol{\lambda}(\boldsymbol{a}) = (\lambda_{1},\ldots,\lambda_{n_{0}})\oplus \boldsymbol{\lambda}'(\boldsymbol{a}')\). Since \((d_{1},\ldots,d_{n_{0}})\prec (\lambda_{1},\ldots,\lambda_{n_{0}})\), we deduce that \(\boldsymbol{d}\prec \boldsymbol{\lambda}(\boldsymbol{a})\).
\end{proof}

Combining Theorem \ref{thetaThm} with Proposition \ref{kwd2d} shows an improved sufficient
condition for the sequence $\boldsymbol d$ to be a diagonal of a positive compact operator with one-dimensional kernel, hence a weaker condition than strong $1$-majorization is still sufficient. This gives the sufficiency direction of Theorem \ref{main}, which is proved in the next section.

\section{The necessary condition for diagonals of compact positive operators} \label{S4}

The following lemma follows from the adjugate formula for the inverse of an invertible matrix, \cite[Section 0.8.2]{HJ}. Lemma \ref{adj} relates the determinant of an invertible linear map to its compression to the subspace of codimension $1$.

\begin{lem}\label{adj}
Suppose that $A$ is an invertible linear operator on a finite-dimensional Hilbert space $\mathcal H_N$.
Let $e \in \mathcal H_N$ be a unit vector, and let $P$ be the orthogonal projection onto $e^\perp$. Then, 
\[
\frac{\det (PAP|_{e^\perp})}{\det A} = \langle A^{-1} e, e \rangle.
\]
\end{lem}

The following lemma contains the key codimension-one compression argument. \eqref{eq:interlace} is just interlacing. \eqref{eq:gap-sum} is a trace identity, which is immediate for trace class operators. Finally, \eqref{eq:gg} is a consequence of the rank-one perturbation spectral product formula due to G\'erard and Grellier, which was introduced in \cite[Proposition 1]{gg1}, and then extended in \cite[Proposition 1]{gg2}. We include a direct proof by finite-dimensional approximation, since the non-trace-class case is important for our application.

\begin{lem}\label{lem:compression}
Suppose $T$ is a compact positive operator with positive eigenvalues $\lambda_1 \ge \lambda_2 \ge \ldots > 0$ listed with multiplicity.
Let $e\in \mathcal H$ be a unit vector, and let $P$ be the orthogonal projection onto $e^\perp$. Define $B=PTP\big|_{e^\perp}$ to be the compression of $T$ to $e^\perp$.

Then, $B$ is a positive compact operator with positive eigenvalues
$ \mu_1\geq\mu_2\geq\ldots>0$
satisfying
\begin{align}
  \lambda_n\geq\mu_n\geq\lambda_{n+1} &\qquad\text{for all }n\in \N,
  \label{eq:interlace}\\
  \sum_{n=1}^{\infty}(\lambda_n-\mu_n)&=\langle Te, e\rangle ,
  \label{eq:gap-sum}\\
 t \cdot \langle (t\mathbf I +T)^{-1}e, e \rangle & =
\prod_{k=1}^{\infty}\frac{t+\mu_k}{t+\lambda_k} \qquad\text{for \ } t\in \C \setminus \overline{\{-\lambda_k: k\in \N\}}.  \label{eq:gg}
\end{align}
\end{lem}

\begin{proof}
Without loss of generality, we may assume \(e\notin\ker T\), since otherwise the conclusions are trivial. An interlacing theorem for eigenvalues of self-adjoint operators \cite[Theorem 2]{DD}
 gives \eqref{eq:interlace}.
Let $(f_k)_{k=1}^{\infty}$ be an orthonormal sequence such that $Tf_k = \lambda_k f_k$ for $k\in \N$. For $m\in \N$ define the truncated operator $T_m$ and its compression $B_m$ to $e^\perp$ as
\[
  T_m=\sum_{k=1}^{m}\lambda_k\, (f_k\otimes f_k),
  \qquad
  B_m=PT_mP\big|_{e^\perp}.
\]
Let $g_m$ be the orthogonal projection of $e$ onto $\ker T_m$. If $g_m=0$ for some $m$, then $e\in \lspan\{f_1,\ldots,f_m\}$. Hence, $\mu_n=\lambda_{n+1}$ for $n\ge m$, and \eqref{eq:gap-sum} follows from 
\[
\sum_{n=1}^{\infty}(\lambda_n-\mu_n) = \sum_{n=1}^m \lambda_n - \sum_{n=1}^{m-1} \mu_n =
\tr T_m-\tr B_m = \langle Te,e \rangle.
\]
Likewise, \eqref{eq:gg} follows from Lemma \ref{adj}. Hence, we can assume that $g_m \ne 0$ for all $m$.

Let $Q$ be the orthogonal projection onto $\ker T$. Note that
\begin{equation}
||g_m||^2 =1-\sum_{k=1}^{m}|\langle e, f_k \rangle|^2
  =\|Qe\|^2 +\sum_{k>m} |\langle e, f_k \rangle|^2>0.
  \label{eq:alpha-m}
\end{equation}
Thus, the subspace
\[
 E_m:=\operatorname{span}\{e,\operatorname{ran}T_m\} =\operatorname{ran}T_m\oplus\operatorname{span}\{g_m\}
\]
is an invariant subspace of $T_m$, and $T_m|_{E_m}$ has eigenvalues
$\lambda_1,\ldots,\lambda_m,0$.  The compression of $T_m$ to
$E_m\cap e^\perp=P(\operatorname{ran}T_m)$ is positive definite and has
the same $m$ positive
eigenvalues as $B_m$, denote them by
\[
  \mu^{(m)}_{1}\geq\ldots\geq\mu^{(m)}_{m}>0.
\]  
Let $t>0$.
Applying Lemma \ref{adj} to $A=(t\mathbf I + T_m)|_{E_m}$ and its compression to $E_m \cap e^\perp$ yields
\begin{align}
 \frac{1}{t}\prod_{k=1}^{m}\frac{t+\mu^{(m)}_{k}}{t+\lambda_k}
  =  \frac{\det (PAP|_{E_m \cap e^\perp})}{\det A} =
   \langle A^{-1} e, e \rangle
  &=\langle (t\mathbf I +T_m)^{-1}e, e \rangle \notag\\
  &=\frac{||g_m||^2}{t}+\sum_{k=1}^{m} \frac{|\langle e, f_k \rangle|^2}{t+\lambda_k}.
  \label{eq:finite-product}
\end{align}
The last equality follows by expanding the vector $e$ with respect to the eigenvectors of $T_m|_{E_m}$.
The same compression  of $T_m$ to the subspace $E_m \cap e^\perp$ gives the ordinary trace identity
\begin{equation}
  \sum_{k=1}^{m}(\lambda_k-\mu^{(m)}_{k})
  =\langle T_m e, e \rangle.
  \label{eq:finite-trace}
\end{equation}

Since $B_m\to B$ in operator norm, we have $\mu^{(m)}_{k}\to\mu_k$ as $m\to \infty$ for each fixed $k$ by Courant-Fischer min-max theorem.
Fix $0\leq K<m$.
Finite interlacing gives
\[
\lambda_1 \ge \mu^{(m)}_{1} \ge \lambda_2 \ge \mu^{(m)}_{2} \ge \ldots \ge \lambda_m \ge \mu^{(m)}_{m} >0.
\]
Finite interlacing and telescoping also give
\begin{equation}
  0\leq
  \sum_{k=K+1}^{m}(\lambda_k-\mu^{(m)}_{k})
  \le \sum_{k=K+1}^{m-1}(\lambda_k-\lambda_{k+1})+(\lambda_{m} - \mu^{(m)}_{m})
  <\lambda_{K+1}.
  \label{eq:tail-gap}
\end{equation}
Since $\langle T_m e, e \rangle \to \langle Te, e\rangle$, by \eqref{eq:finite-trace} and \eqref{eq:tail-gap} we have
\[
  0\leq
  \langle Te,e \rangle -\sum_{k=1}^{K}(\lambda_k-\mu_k) = \lim_{m\to \infty} \bigg( \langle T_m e,e \rangle -\sum_{k=1}^{K}(\lambda_k-\mu^{(m)}_k) \bigg)
  \leq\lambda_{K+1}.
\]
Letting $K\to\infty$ proves the trace identity \eqref{eq:gap-sum}.

For fixed $t>0$, equations \eqref{eq:interlace},
\eqref{eq:tail-gap}, and $\log x \le x-1$ for $x\ge 1$, imply
\begin{equation}
  0\leq
  \sum_{k=K+1}^{m}
  \log\frac{t+\lambda_k}{t+\mu^{(m)}_{k}}
  \leq
  \frac{1}{t}
  \sum_{k=K+1}^{m}(\lambda_k-\mu^{(m)}_{k})
  \leq\frac{\lambda_{K+1}}{t}.
  \label{eq:log-tail}
\end{equation}
Thus, the tails are uniform in $m$, and
\[
e^{-\lambda_{K+1}/t} \prod_{k=1}^{K}\frac{t+\mu^{(m)}_{k}}{t+\lambda_k} \le \prod_{k=1}^{m}\frac{t+\mu^{(m)}_{k}}{t+\lambda_k} 
= \prod_{k=1}^{K}\frac{t+\mu^{(m)}_{k}}{t+\lambda_k} \cdot \prod_{k=K+1}^{m}\frac{t+\mu^{(m)}_{k}}{t+\lambda_k} 
\le  \prod_{k=1}^{K}\frac{t+\mu^{(m)}_{k}}{t+\lambda_k}.
\]
First letting $m\to \infty$, and then letting $K\to \infty$,  shows that the right hand side of \eqref{eq:finite-product} after multiplying by $t$  converges to the infinite product below.
Hence, by \eqref{eq:alpha-m} we have
\begin{align}
\prod_{k=1}^{\infty}\frac{t+\mu_k}{t+\lambda_k}
 = \|Qe\|^2 + t\sum_{k=1}^{\infty} \frac{|\langle e, f_k \rangle|^2}{t+\lambda_k}
 = t \langle (t\mathbf I +T)^{-1}e, e \rangle.   \label{eq:infinite-product}
\end{align}
This proves \eqref{eq:gg} for $t>0$. Since both sides of \eqref{eq:gg} are meromorphic functions on $\C \setminus \{0\}$ and agree on the positive reals, we get the desired conclusion.
\end{proof}

To see that \eqref{eq:gg} is essentially the G\'erard-Grellier formula, observe that $P T^{1/2} (PT^{1/2})^*=PTP$ and $(PT^{1/2})^* P T^{1/2} =T^{1/2}PT^{1/2}$ have the same non-zero eigenvalues.
Hence, a co-dimension one compression has the same positive eigenvalues as a rank one perturbation
\[
T^{1/2}PT^{1/2}  = T^{1/2}(\mathbf I - e \otimes e) T^{1/2} = T - T^{1/2}e \otimes T^{1/2}e.
\]
The G\'erard-Grellier formula can also be deduced from the work of Simon \cite[Theorem I.13]{Sim1995} on rank-one perturbations.

As a corollary of Lemma \ref{lem:compression} we deduce a strengthening of the trace identity \eqref{eq:gap-sum}.

\begin{cor}\label{cor:compression}
In addition, suppose that $\dim \ker T=p\in \N$. Let $Q$ be the orthogonal projection onto $\ker T$, and let $e\in \mathcal H$ be a unit vector satisfying $Qe\neq 0$.
Then, $\dim \ker B=p-1$ and
\begin{equation}
  \prod_{n=1}^{\infty}\frac{\mu_n}{\lambda_n}=  \|Qe\|^2.
  \label{eq:gap-product}
\end{equation}
Consequently,
\begin{equation}
  \sum_{n=1}^{\infty}
  \frac{\lambda_n-\mu_n}{\lambda_n} <\infty.
  \label{eq:relative-gaps}
\end{equation}
\end{cor}

\begin{proof}
If $x\in e^\perp$ and $Bx=0$, then positivity of $T$ gives
\[
  0=\langle Bx, x\rangle =\langle Tx, x \rangle =\| T^{1/2}x \|^2.
\]
Thus $x\in\ker T$. That is, \(\ker B = \ker T\cap e^\perp\). Since the nonzero vector $Qe\in\ker T$ does not
belong to $e^\perp$, we deduce that $\dim\ker B\leq p-1$. On the other hand, 
\[\dim\ker B = \dim(\ker T\cap e^\perp)\geq \dim\ker T - \operatorname{codim}e^{\perp} = p-1.\]

 Expanding the vector $e$ in the eigenbasis of $T$ gives the right equality in \eqref{eq:infinite-product}, and the other equality follows from Lemma \ref{lem:compression}. Next we  take the limit in \eqref{eq:infinite-product} as $t\to 0$.
Dominated convergence sends the series in the middle of \eqref{eq:infinite-product} to zero.  On the other hand,
for every $k$,
\[
  -\log\frac{t+\mu_k}{t+\lambda_k}
 \nearrow
  -\log\frac{\mu_k}{\lambda_k} \qquad\text{as }t \searrow 0,
\]
so by monotone convergence and \eqref{eq:infinite-product} we have
\[
 \sum_{k=1}^{\infty}\log\frac{\mu_k}{\lambda_k}
  = \log \|Qe\|^2.
\]
This proves \eqref{eq:gap-product}.  Finally,
$1-x\leq-\log x$ for $0<x\leq1$, and hence
\[
  \sum_{k=1}^{\infty}\frac{\lambda_k-\mu_k}{\lambda_k}
  =\sum_{k=1}^{\infty}\left(1-\frac{\mu_k}{\lambda_k}\right)
  \leq
  \sum_{k=1}^{\infty}\log\frac{\lambda_k}{\mu_k}
  =-\log \|Qe\|^2. \qedhere
\]
\end{proof}

We are now ready to give a proof of Theorem \ref{main}.

\begin{proof}[Proof of  Theorem \ref{main}]
First we will prove the necessity direction. Suppose $\boldsymbol d$ is a diagonal of $T$
with respect to an orthonormal basis $(e_i)_{i=1}^{\infty}$.
Let $(f_k)_{k=0}^{\infty}$ be an orthonormal basis such that $Tf_k = \lambda_k f_k$ for $k\in \N$ and $f_0\in\ker T$.  
Set
\[
  a_i=|\langle{e_i},{f_0} \rangle|^2.
\]
Parseval's identity gives $\sum_i a_i=1$, so there is an index $N$
with $a_N>0$.  Moreover, $a_N<1$. Otherwise $e_N$ would be a scalar
multiple of $f_0$, contrary to $d_N>0$.

We apply Lemma~\ref{lem:compression} and Corollary \ref{cor:compression} with $e=e_N$, and define $ \delta_n=\lambda_n-\mu_n$ for $n\in \N$.
By \eqref{eq:interlace}, \eqref{eq:gap-sum}, and \eqref{eq:relative-gaps}
\begin{equation}
  \delta_n\geq0,
  \qquad
  \sum_{n=1}^{\infty}\delta_n=d_N,
  \qquad
  \sum_{n=1}^{\infty}\frac{\delta_n}{\lambda_n}<\infty.
  \label{eq:delta-properties}
\end{equation}
Define
\begin{equation}
  \theta_j=
  \begin{cases}
    \lambda_j, & j<N,\\[1mm]
    \displaystyle\sum_{n=j}^{\infty}\delta_n, & j\ge N.
  \end{cases}
  \label{eq:theta-definition}
\end{equation}

Interlacing gives
\[
  0\leq\delta_n\leq\lambda_n-\lambda_{n+1}.
\]
Consequently, for $j\geq N$,
\[
  0\leq\theta_j
  \leq\sum_{n=j}^{\infty}(\lambda_n-\lambda_{n+1})
  =\lambda_j.
\]
This proves \eqref{m2}.

The sequence $\theta$ is nonincreasing on both parts of its definition;
if $N>1$, then at the splice
\[
  \theta_N\leq\lambda_N\leq\lambda_{N-1}=\theta_{N-1}.
\]
Furthermore, for $j\geq N$, by \eqref{eq:delta-properties}
\begin{equation}
  0\leq\frac{\theta_j}{\lambda_j}
  \leq
  \sum_{n=j}^{\infty}\frac{\delta_n}{\lambda_n}
  \to0 
  \qquad \text{as }j\to \infty.
  \label{eq:theta-small}
\end{equation}
This proves \eqref{m3}.

If $j<N$, then \eqref{m1} gives
\begin{equation}
  \sum_{n=1}^{j}d_n
  \leq\sum_{n=1}^{j}\lambda_n
  =\sum_{n=1}^{j-1}\lambda_n+\theta_j.
  \label{eq:prefix-before-j}
\end{equation}
Let $B$ be the compression of $T$ to $e_N^\perp$ with eigenvalues $\mu_1 \ge \mu_2 \ge \ldots > 0$.
Since the sequence $(d_i)_{i \ne N}$ is a diagonal of $B$, majorization for $j\geq N$ gives
\[
  \sum_{i=1}^{j}d_i-d_N
  \leq\sum_{n=1}^{j-1}\mu_n.
  \]
  Hence, by \eqref{eq:gap-sum}
  \[
  \sum_{i=1}^{j}d_i
  \le
  \langle Te_N, e_N \rangle + \sum_{n=1}^{j-1}\mu_n
  =
  \sum_{n=1}^{\infty}\delta_n
  +\sum_{n=1}^{j-1}(\lambda_n-\delta_n)
  =\sum_{n=1}^{j-1}\lambda_n+\theta_j.
\]
This proves \eqref{m4}.  

Finally, by \eqref{eq:relative-gaps} and \eqref{eq:theta-definition}
\begin{equation}
  \sum_{j=N}^{\infty}
  \frac{\theta_j-\theta_{j+1}}{\lambda_j}
  =\sum_{j=N}^{\infty}\frac{\delta_j}{\lambda_j}<\infty.
\end{equation}
This proves \eqref{m5} and completes the necessity proof.  

To prove the other direction, assume that there exists a nonincreasing sequence \(\boldsymbol{\theta}\) such that \eqref{m1}--\eqref{m5} hold.
By Theorem \ref{thetaThm} there exists a sequence $\boldsymbol a = (a_j)$ in \([0,1)\) with \(\sum_{n=1}^{\infty}a_{n} = 1\) such that
$\boldsymbol{d}\prec \boldsymbol{\lambda}(\boldsymbol{a})$. Since $\boldsymbol{\lambda}(\boldsymbol{a})$ is a diagonal of $T$, by Proposition \ref{kwd2d} so is $\boldsymbol d$.
\end{proof}

\section{Characterization of diagonals of compact operators} \label{S5}

In this section we show an extension of Theorem \ref{main} to compact positive operators with finite-dimensional kernels, see Theorem \ref{zker}. We also deduce a full characterization of diagonals of compact self-adjoint operators in Theorem \ref{compnew}.

\begin{thm}\label{zker} Suppose \(T\) is a positive compact operator with list of positive eigenvalues \(\boldsymbol{\lambda}\) and \(p=\dim\ker T <\infty\). Let \(\boldsymbol{d}\in c_{0}^{+}\), and set $q=\#\{n\in\N: d_n =0\}$. 

The sequence \(\boldsymbol{d}\) is a diagonal of \(T\) if and only if $z:=p-q \ge 0$ and there exists an integer \(N_{0}>z\) and a nonincreasing sequence \(\boldsymbol{\theta}\) such that the following conditions hold:
\begin{equation}\label{zker-1}\boldsymbol{d}\prec \boldsymbol{\lambda}, \end{equation}
\begin{equation}\label{zker1}\frac{\theta_{n}}{\lambda_{n-z+1}^{\downarrow}}\to 0 \qquad\text{as }n\to\infty,\end{equation}
\begin{equation}\label{zker2}\sum_{n=1}^{N}d_{n}^{\downarrow}\leq \sum_{n=1}^{N-z}\lambda_{n}^{\downarrow} + \theta_{N}\quad\text{for all }N\geq N_{0},\end{equation}
\begin{equation}\label{zker3}\sum_{n=z}^{\infty}\frac{\theta_{n}-\theta_{n+1}}{\lambda_{n-z+1}^{\downarrow}} <\infty.\end{equation} 
\end{thm}

\begin{proof} 
First we will prove the necessity direction. Suppose $\boldsymbol d$ is a diagonal of $T$
with respect to an orthonormal basis $(e_n)_{n=1}^{\infty}$. Note that $d_n=0$ implies that $e_n \in \ker T$. Therefore, $\mathcal H'= \overline{\lspan}\{e_n: d_n \ne 0\}$ is an invariant subspace of $T$. The restricted operator $T'=T|_{\mathcal H'}$ has positive eigenvalues $\boldsymbol \lambda^{\downarrow}$,  $T'$ has strictly positive diagonal $\boldsymbol d^\downarrow$, and $\dim \ker T'=z$.
Hence, without loss of generality, we will assume \(\boldsymbol{d} = \boldsymbol{d}^{\downarrow}\) is strictly positive, \(\boldsymbol{\lambda} = \boldsymbol{\lambda}^{\downarrow}\), and $\dim \ker T=z$.

Let $(f_k)_{k=1}^{\infty}$ be an orthonormal sequence such that $Tf_k = \lambda_k f_k$ for $k\in \N$, and let \(Q\) be the orthogonal projection onto \(\ker T\).
We will prove this by induction on \(z = \dim\ker T\). For \(z=0\), note that \eqref{zker-1}-\eqref{zker3} all hold with \(\theta_{n} = 0\) for all \(n\). In particular, note that \eqref{zker-1} follows from Theorem \ref{kp}(i). This establishes the base case.

Next, for the inductive step, suppose \(\dim\ker T = z>0\). Select any \(N\in\N\) such that \(Qe_{N}\neq 0\). 
Let $B$ be the compression of $T$ to $e_N^\perp$ with positive eigenvalues $\mu_1 \ge \mu_2 \ge \ldots>0$. We apply Lemma \ref{lem:compression} and Corollary \ref{cor:compression} with $e=e_N$, and define $ \delta_n=\lambda_n-\mu_n$ for $n\in \N$.
By \eqref{eq:interlace}, \eqref{eq:gap-sum}, and \eqref{eq:relative-gaps}
\begin{equation}
  \delta_n\geq0,
  \qquad
  \sum_{n=1}^{\infty}\delta_n=d_N,
  \qquad
  \sum_{n=1}^{\infty}\frac{\delta_n}{\lambda_n}<\infty.
  \label{delta-properties}
\end{equation}
Define the sequence $\boldsymbol \theta'$ by
\begin{equation}
  \theta'_j=
  \begin{cases}
    \lambda_j, & j<N,\\[1mm]
    \displaystyle\sum_{n=j}^{\infty}\delta_n, & j\ge N.
  \end{cases}
  \label{theta-definition}
\end{equation}
The sequence $\boldsymbol \theta'$ is nonincreasing on both parts of its definition;
if $N>1$, then at the splice
\[
  \theta'_N\leq\lambda_N\leq\lambda_{N-1}=\theta'_{N-1}.
\]
Furthermore, for $j\geq N$, by \eqref{delta-properties}
\begin{equation}
  0\leq\frac{\theta'_j}{\lambda_j}
  \leq
  \sum_{n=j}^{\infty}\frac{\delta_n}{\lambda_n}
  \to0 
  \qquad \text{as }j\to \infty.
  \label{theta-small}
\end{equation}
Finally, by \eqref{delta-properties} and \eqref{theta-definition}
\begin{equation}
  \sum_{j=N}^{\infty}
  \frac{\theta'_j-\theta'_{j+1}}{\lambda_j}
  =\sum_{j=N}^{\infty}\frac{\delta_j}{\lambda_j}<\infty.
  \label{theta-final-variation}
\end{equation}

By Corollary \ref{cor:compression}, we have \(\dim\ker B = z-1\). The sequence $\tilde{\boldsymbol{d}}: = (d_i)_{i \ne N}$ is a diagonal of $B$. By the inductive hypothesis we can choose \(N_{0}\in\N\) and a nonincreasing sequence \((\tilde{\theta}_{n})\) such that
\begin{equation}\label{z1}
\frac{\tilde{\theta}_{j}}{\mu_{j-(z-1)+1}} = \frac{\tilde{\theta}_{j}}{\mu_{j-z+2}}\to 0 \quad\text{as } j\to\infty,
\end{equation}
for $j\geq \max\{N,N_{0}\}$ we have
\begin{equation}\label{z2}
\sum_{n=1}^{j}d_{n} - d_{N}= \sum_{n=1}^{j-1}\tilde{d}_{n} \leq \sum_{n=1}^{(j-1)-(z-1)}\mu_{n} + \tilde{\theta}_{j-1} = \sum_{n=1}^{j-z}\mu_{n} + \tilde{\theta}_{j-1},
\end{equation}
and
\begin{equation*}
\sum_{n=z}^{\infty}\frac{\tilde{\theta}_{n-1}-\tilde{\theta}_{n}}{\mu_{n-z+1}} = \sum_{n=z-1}^{\infty}\frac{\tilde{\theta}_{n}-\tilde{\theta}_{n+1}}{\mu_{n-z+2}}<\infty.
\end{equation*}

Define $\theta_j: = \theta'_{j-z+1}  + \tilde{\theta}_{j-1}$ for $j\ge z$, and in any nonincreasing way for the initial segment. By \eqref{theta-small} and \eqref{z1} we have \eqref{zker1}.
By \eqref{z2} and \eqref{eq:gap-sum} we have \eqref{zker2} 
  \[
  \sum_{n=1}^{j}d_n
  \le
  \langle Te_N, e_N \rangle + \sum_{n=1}^{j-z}\mu_n + \tilde{\theta}_{j-1}
  =
  \sum_{n=1}^{\infty}\delta_n
  +\sum_{n=1}^{j-z}(\lambda_n-\delta_n)  + \tilde{\theta}_{j-1}
  =\sum_{n=1}^{j-z}\lambda_n+\theta'_{j-z+1}  + \tilde{\theta}_{j-1}.
\]
Finally, by interlacing \eqref{eq:interlace}, \eqref{theta-final-variation}, and \eqref{theta-definition} we have \eqref{zker3}
\begin{equation*}
  \sum_{j=z}^{\infty}
  \frac{\theta_j-\theta_{j+1}}{\lambda_{j-z+1}}
  \le \sum_{j=z}^{\infty}
  \frac{\theta'_{j-z+1}-\theta'_{j-z+2}}{\lambda_{j-z+1}}
  + \sum_{j=z}^{\infty}
  \frac{\tilde \theta_{j-1}-\tilde \theta_{j}}{\mu_{j-z+1}}
  <\infty.
\end{equation*}
This completes the necessity proof.  

Next, we prove the sufficiency direction. Note that if we can find a positive compact operator \(T'\) with positive eigenvalue list $\boldsymbol \lambda$ and \(z\)-dimensional kernel and diagonal \(\boldsymbol{d}^{\downarrow}\), then the operator \(T = \mathbf{0}_{q}\oplus T'\) is the desired operator, where \(\mathbf{0}_{q}\) is the zero operator on a \(q\)-dimensional space. Thus, we may assume \(\boldsymbol{d} = \boldsymbol{d}^{\downarrow}\) is strictly positive, hence \(z=p\). Moreover, if \(z=0\), then from Theorem \ref{kp}(i) we see that \eqref{zker-1} alone is sufficient to imply that \(\boldsymbol{d}\) is a diagonal. Thus we may also assume \(z>0\). Finally, from \eqref{zker1}, we see that by possibly increasing \(N_{0}\) we may assume 
\begin{equation}\label{zker5}\theta_{n}\leq \lambda_{n-z+1}^{\downarrow}\quad \text{for }\ n\geq N_{0}.\end{equation}

Find a sequence of \(z\) distinct indices \(n_{1},n_{2},\ldots,n_{z}\geq N_{0}\) such that
\[s:=\sum_{i=1}^{z}d_{n_{i}} \leq d_{N_{0}}.\]
Let \(\tilde{\boldsymbol{d}}\) denote the nonincreasing rearrangement of the sequence \(\boldsymbol{d}\) with the terms \(d_{n_{1}},\ldots,d_{n_{z}}\) deleted and replaced by the single term \(s\).
Let \(N\in\N\) be arbitrary.
If the terms \(\tilde{d}_{1},\ldots,\tilde{d}_{N}\) include the term \(s\), then their sum is equal to the sum of \(N+z-1\) of the \(d_{n}\)'s. Otherwise, their sum is the sum of \(N\) of the \(d_{n}\)'s. In either case for \(N\geq N_{0}\) we have
\begin{equation}\label{zker4}\sum_{n=1}^{N}\tilde{d}_{n} \leq \sum_{n=1}^{N+z-1}d_{n}\leq \sum_{n=1}^{N-1}\lambda_{n} + \theta_{N+z-1}\leq \sum_{n=1}^{N}\lambda_{n}.\end{equation}
Since \(s\leq d_{N_{0}}\) we deduce that \(\tilde{d}_{n} = d_{n}\) for \(n\leq N_{0}\). Thus, the above inequality and \eqref{zker-1} imply that \(\tilde{\boldsymbol{d}}\prec \boldsymbol{\lambda}\). Next, define
\[\tilde{\theta}_{n} = \begin{cases} \lambda_{n} & n<N_{0},\\ \theta_{n+z-1} & n\geq N_{0}.\end{cases}\]
Note that by \eqref{zker5} we have \(\lambda_{N_{0}-1}\geq \lambda_{N_{0}}\geq \theta_{N_{0}+z-1} = \tilde{\theta}_{N_{0}}\), and hence \(\tilde{\boldsymbol{\theta}}\) is nonincreasing.
By \eqref{zker1} we deduce that \(\tilde{\theta}_{n}/\lambda_{n}\to 0\). 
By \eqref{zker4} for every \(N\) we have
\[\sum_{n=1}^{N}\tilde{d}_{n}\leq \sum_{n=1}^{N-1}\lambda_{n} + \tilde{\theta}_{N}.\]
Note that by \eqref{zker3} we have
\[\sum_{n=N_{0}}^{\infty}\frac{\tilde{\theta}_{n} - \tilde{\theta}_{n+1}}{\lambda_{n}} = \sum_{n=N_{0}}^{\infty}\frac{\theta_{n+z-1} - \theta_{n+z}}{\lambda_{n}} = \sum_{n=N_{0}+z-1}^{\infty}\frac{\theta_{n} - \theta_{n+1}}{\lambda_{n-z+1}}<\infty,\]
and hence \(\sum_{n=1}^{\infty}\frac{\tilde{\theta}_{n} - \tilde{\theta}_{n+1}}{\lambda_{n}}<\infty\).

Now, we may apply Theorem \ref{main} to deduce that \(\tilde{\boldsymbol{d}}\) is a diagonal of a positive compact operator \(\tilde{T}\) with positive eigenvalues \(\boldsymbol{\lambda}\) and \(\dim\ker\tilde{T} = 1\).  For \(M_{0}\) sufficiently large \((\tilde{d}_{n})_{n=1}^{M_{0}-z+1}\oplus\mathbf{0}_{z-1}\), where \(\mathbf{0}_{z-1}\) is a sequence of \(z-1\) zeros, majorizes \((d_{n})_{n=1}^{M_{0}}\), and \(\tilde{d}_{n-z+1} = d_{n}\) for \(n>M_{0}\).
Note that \(\tilde{\boldsymbol{d}}\oplus\mathbf{0}_{z-1}\) is a diagonal of \(T\simeq \tilde{T}\oplus\mathbf{0}\), where \(\mathbf{0}\) is the zero operator on a \((z-1)\)-dimensional space. 
Therefore, by adjusting a finite chunk of the basis vectors corresponding to  \(\tilde{\boldsymbol{d}}\oplus\mathbf{0}_{z-1}\), we deduce that \(\boldsymbol{d}\) is a diagonal of \(T\). 
More formally we apply Theorem \ref{horn} in conjunction with \cite[Lemma 4.5]{mbjj7}.
\end{proof}

 In \cite{lw} the term \(p\)-majorization was used for what we are now calling \textit{strong} \(p\)-majorization. We chose to change the terminology in order to emphasize the fact that strong \(p\)-majorization is a strictly stronger condition than is needed to characterize diagonals. The correct condition is given in Theorem \ref{zker}, and thus we propose the following new definition of \(p\)-majorization.

\begin{defn}\label{emaj}
Suppose that \(\boldsymbol\lambda:=(\lambda_{n})_{n=1}^{\infty}\in c_0^{+}\) and \(\boldsymbol{d}:=(d_{n})_{n=1}^{\infty}\in c_0^+\). Let $p\in\N_{0}$. 

(i) Suppose that $\boldsymbol \lambda$ has infinite support. We say that \(\boldsymbol{\lambda}\) \textit{\(p\)-majorizes} \(\boldsymbol{d}\), and we write \(\boldsymbol{d}\preccurlyeq_{p}\boldsymbol{\lambda}\), if \(\boldsymbol{d}\prec\boldsymbol{\lambda}\) and
there exists a nonnegative, nonincreasing sequence \(\boldsymbol{\theta} = (\theta_{n})_{n=1}^{\infty}\) such that 
\begin{equation}\label{emaj1}
\frac{\theta_{n}}{\lambda_{n}^\downarrow }\to 0\quad\text{as }n\to\infty,
\end{equation}
\begin{equation}\label{emaj2}
\sum_{i=1}^{n+p}d_{i}^{\downarrow} \le \sum_{i=1}^{n}\lambda_{i}^{\downarrow} + \theta_{n+1} \quad\text{for all }n\in\N,
\end{equation}
and
\begin{equation}\label{emaj3}
\sum_{n=1}^{\infty}\frac{\theta_{n} - \theta_{n+1}}{\lambda_{n}^{\downarrow}}<\infty.
\end{equation}

(ii) Suppose that $\boldsymbol \lambda$ has finite support. We say that \(\boldsymbol{\lambda}\) \textit{\(p\)-majorizes} \(\boldsymbol{d}\), and we write \(\boldsymbol{d}\preccurlyeq_{p}\boldsymbol{\lambda}\), if \(\boldsymbol{d}\prec\boldsymbol{\lambda}\) and
\[
 p \le \#|\{i\in \N: d_i \ne 0\}| - \#|\{i\in \N: \lambda_i \ne 0\}|.
\]
\end{defn}

The condition \eqref{emaj1} in Definition \ref{emaj} is redundant, since it is implied by \eqref{emaj3}. We include it in the definition to make it obvious that approximate $p$-majorization is implied by $p$-majorization. Indeed, the three types of majorization considered in this paper impose different constraints on the sequence $\boldsymbol{\theta}$ satisfying \eqref{emaj2}. Approximate $p$-majorization corresponds to \eqref{emaj1}, strong $p$-majorization to $\boldsymbol \theta$ eventually vanishing, whereas $p$-majorization to \eqref{emaj3}. 
With this definition, we can refine Theorem \ref{kp} to give a complete Schur-Horn Theorem for positive compact operators. Part (i) is just a convenient reformulation of Theorem \ref{zker}. Parts (ii) and (iii) were already present in Theorem \ref{kp}, which was proved in \cite[Corollary 3.5]{lw}.

\begin{thm}\label{kpnew}
Let $T$ be a compact positive operator on $\mathcal H$ with the eigenvalue list $\boldsymbol\lambda \in c^{+}_0$. 
Let $\boldsymbol d \in c^+_0$, and set \(q = \#|\{i\in\N : d_{i}=0\}|\). Then, the following hold:
\begin{enumerate}
\item If $p:=\dim \ker T<\infty$, then $\boldsymbol d \in \mathcal{D}(T)$ if and only if \(z:=p-q\geq 0\) and  $\boldsymbol{d}\preccurlyeq_{z}\boldsymbol{\lambda}$.
\item If $\dim \ker T =\infty$ and \(q<\infty\), then $\boldsymbol d \in \mathcal{D}(T)$ if and only if  $\boldsymbol{d}\prec_{p}\boldsymbol{\lambda}$ for all $p\in \N$.
\item If $\dim \ker T =\infty$ and \(q=\infty\), then $\boldsymbol d \in \mathcal{D}(T)$ if and only if  $\boldsymbol{d}\prec\boldsymbol{\lambda}$.
\end{enumerate}
\end{thm}

Observe that, if $\boldsymbol d \prec \boldsymbol\lambda$, then all three cases in Theorem \ref{kpnew} can be neatly combined into one succinct condition:
\begin{equation*}
\boldsymbol d \in \mathcal{D}(T) \iff \#|\{i: d_i=0\}|\le \dim \ker T \le \sup\{z \in \N_0: \boldsymbol{d}\preccurlyeq_{z}\boldsymbol{\lambda}\} +\#|\{i: d_i=0\}|.
\end{equation*}
Using this observation we can show a refinement of Theorem \ref{comp} by characterizing diagonals of compact self-adjoint operators.

\begin{thm}\label{compnew}
Let $T$ be a compact self-adjoint operator on $\mathcal H$ with the eigenvalue list $\boldsymbol\lambda \in c_0$. 
Let $\boldsymbol d \in c_0$. Let \(\sigma_{+}\) and \(\sigma_{-}\) be the positive excess and negative excess, respectively, that is,
\[\sigma_{+} = \liminf_{n\to\infty} \sum_{i=1}^n (\lambda_i^{+ \downarrow} - d_i^{+ \downarrow})\quad\text{and}\quad \sigma_{-} = \liminf_{n\to\infty} \sum_{i=1}^n (\lambda_i^{- \downarrow} - d_i^{- \downarrow}).\]
Set
\[
z_+=\sup\{z \in \N_0: \boldsymbol{d}_+\preccurlyeq_{z}\boldsymbol{\lambda}_+\}
\quad\text{and}\quad
z_-=\sup\{z \in \N_0: \boldsymbol{d}_-\preccurlyeq_{z}\boldsymbol{\lambda}_-\}.
\]

The sequence $\boldsymbol d$ is a diagonal of $T$ if and only if all necessary conditions \eqref{p5v3}-\eqref{p4v3} in Theorem \ref{comp} hold and the following condition holds:
\begin{equation}\label{cha}
\sigma_{+}=\sigma_{-}=0 \implies \dim \ker T \le z_++z_-+\#|\{i: d_i=0\}| .
\end{equation}
\end{thm}

\begin{proof} Suppose that $\boldsymbol d$ is a diagonal of $T$. By Theorem \ref{comp} it remains to show \eqref{cha}. Suppose that $\sigma_{+}=\sigma_{-}=0$.  Without loss of generality we can assume $z_+$, $z_-$, and $\#|\{i: d_i=0\}|$ are all finite. 
By Theorem \ref{comp2} there exist $z_1,z_2 \in \N \cup \{0,\infty\}$ 
such that
 \begin{enumerate}[(i)]
\item $\#|\{i:\lambda_i=0\}| = z_1+z_2+ \#|\{i: d_i=0\}|$,
\item $(d_{i})_{d_i<0} \in \mathcal D(T_1)$, where  $T_1$ is a self-adjoint operator with eigenvalue list $(\lambda_{i})_{\lambda_i<0} \oplus 0_{z_1}$,
\item $(d_{i})_{d_i>0} \in \mathcal D(T_2)$, where $T_2$ is a self-adjoint operator with eigenvalue list $(\lambda_{i})_{\lambda_i>0} \oplus 0_{z_2}$.
\end{enumerate}

We claim that $z_1$ and $z_2$ are finite. To the contrary, if $z_2=\infty$, then $T$ has an infinite-dimensional kernel. By Theorem \ref{kpnew}(ii) applied to $T_2$, we have $(d_{i})_{d_i>0} \preccurlyeq_z (\lambda_{i})_{\lambda_i>0} \oplus 0_{z_2}$ for all $z\in \N$.
Hence, $\boldsymbol{d}_+\preccurlyeq_{z}\boldsymbol{\lambda}_+$ for all $z\in \N$, which contradicts the assumption $z_+<\infty$. Thus, $z_2<\infty$, and likewise we deduce that $z_1<\infty$.

Suppose that $(d_{i})_{d_i>0}$ is an infinite sequence. Then, by Theorem \ref{kpnew}(i) applied to $T_2$, we have $(d_{i})_{d_i>0} \preccurlyeq_z (\lambda_{i})_{\lambda_i>0} \oplus 0_{z_2}$ for $z=\dim \ker T_2=z_2$. Thus, $z_2 \le z_+$. Now, if $(d_{i})_{d_i>0}$ is a finite sequence, then 
\[
z_2=  \#|\{i\in \N: d_i > 0\}| - \#|\{i\in \N: \lambda_i > 0\}|.
\]
Thus, $z_2=z_+$. Hence, in both cases we reach the same conclusion that $z_2 \le z_+$. Likewise, we deduce that $z_1 \le z_-$. Consequently, by (i)
\[
\dim\ker T =\#|\{i:\lambda_i=0\}| = z_1+z_2+ \#|\{i: d_i=0\}| \le  z_++z_-+\#|\{i: d_i=0\}| .
\]

Conversely, suppose that a sequence $\boldsymbol d$ satisfies  \eqref{p5v3}--\eqref{p4v3} and \eqref{cha}. If $\sigma_++\sigma_->0$, then we apply Theorem \ref{comp}. Next assume that $\sigma_{+}=\sigma_{-}=0$. 

Suppose that $(d_{i})_{d_i>0}$ is a finite sequence. Then, by  \eqref{p1v3} and $\sigma_+=0$, the sequence $(\lambda_{i})_{\lambda_i>0}$ is also finite. Set $z_2=  \#|\{i\in \N: d_i > 0\}| - \#|\{i\in \N: \lambda_i > 0\}|$. Let $T_2$ be a self-adjoint operator with eigenvalue list $(\lambda_{i})_{\lambda_i>0} \oplus 0_{z_2}$. By the Schur-Horn Theorem, $(d_{i})_{d_i>0} \in \mathcal D(T_2)$. Likewise, if  $(d_{i})_{d_i<0}$ is a finite sequence, then we set $z_1=  \#|\{i\in \N: d_i < 0\}| - \#|\{i\in \N: \lambda_i < 0\}|$, and let $T_1$ be a self-adjoint operator with eigenvalue list $(\lambda_{i})_{\lambda_i<0} \oplus 0_{z_1}$, so that $(d_{i})_{d_i<0} \in \mathcal D(T_1)$.

Next suppose that $(d_{i})_{d_i>0}$ is an infinite sequence. For any $z_2 \le z_+$, by Theorem \ref{kpnew}(i)(ii), we have $(d_{i})_{d_i>0} \in \mathcal D(T_2)$, where $T_2$ is a self-adjoint operator with eigenvalue list $(\lambda_{i})_{\lambda_i>0} \oplus 0_{z_2}$. This step applies when \(\boldsymbol{\lambda}_{+}\) has infinite support. If $\boldsymbol \lambda_+$ has finite support, then $z_+=\infty$ and we need to take $z_2=\infty$ to reach the same conclusion. Likewise, if $(d_{i})_{d_i<0}$ is an infinite sequence, then for any $z_1 \le z_-$, we have $(d_{i})_{d_i<0} \in \mathcal D(T_1)$, where $T_1$ is a self-adjoint operator with eigenvalue list $(\lambda_{i})_{\lambda_i<0} \oplus 0_{z_1}$. As before, if $\boldsymbol \lambda_-$ has finite support we take $z_1=\infty$.

Observe that by cardinality conditions \(\eqref{p5v3}\) and \(\eqref{p6v3}\), if one of \(\boldsymbol\lambda_\pm\) has finite support while the corresponding \(\boldsymbol d_{\pm}\) has infinite support, then necessarily $\dim \ker T=\infty$. Hence, by \eqref{cha} we can choose $z_1,z_2 \in \N \cup \{0,\infty\}$ as above that additionally satisfy
\[
\dim\ker T =\#|\{i:\lambda_i=0\}| = z_1+z_2+ \#|\{i: d_i=0\}|.
\]
Since (i)--(iii) hold, by Theorem \ref{comp2} we deduce that $\boldsymbol d \in \mathcal D(T)$.
\end{proof}

\begin{remark}\label{rct}
In practice to check whether  \(\boldsymbol{\lambda}\) \textit{\(p\)-majorizes} \(\boldsymbol{d}\) for infinitely supported $\boldsymbol \lambda$, it is not necessary to test the conditions in Definition \ref{emaj} for all sequences $\boldsymbol \theta$. It suffices to check it for the minimal nonnegative, nonincreasing sequence $\boldsymbol \vartheta$ that satisfies \eqref{emaj2}, that is,
\[
\vartheta_{k+1} = \sup_{n \ge k} \bigg(\sum_{i=1}^{n+p}d_{i}^{\downarrow} - \sum_{i=1}^{n}\lambda_{i}^{\downarrow}\bigg)_+ .
\]
Indeed, for any nonnegative, nonincreasing sequence
\(\boldsymbol \theta =(\theta_n)_{n=1}^{\infty}\) satisfying \eqref{emaj1}, we have
\[
\sum_{n=1}^{\infty}\frac{\theta_n-\theta_{n+1}}{\lambda^\downarrow_n}
=
\frac{\theta_1}{\lambda_1^\downarrow}
+\sum_{n=2}^{\infty}
\theta_n\left(\frac1{\lambda^\downarrow_n}-\frac1{\lambda^\downarrow_{n-1}}\right).
\]
In addition, if \eqref{emaj2} holds, then $\theta_{n+1} \ge \vartheta_{n+1}$ for all $n\in \N$. Hence, if the above series converges, then so does the series $\sum_{n=1}^{\infty}(\vartheta_n-\vartheta_{n+1})/\lambda^\downarrow_n$. In summary, if $\boldsymbol \theta$ satisfies \eqref{emaj1}-\eqref{emaj3}, then so does $\boldsymbol \vartheta$.
\end{remark}

We finish with an explicit example of a positive compact operator \(T\) with a one-dimensional kernel and a sequence $\boldsymbol d$, with the property that \(\boldsymbol{d}\) is approximately \(1\)-majorized by the eigenvalue sequence of \(T\), but \(\boldsymbol{d}\notin\mathcal{D}(T)\).

\begin{ex}\label{exam}
Let
\[
\lambda_n=\frac{n+3}{2^n},
\qquad
d_n=\frac{2n+1}{2^n},
\qquad n\in\N,
\]
and let \(T=\operatorname{diag}(0,\lambda_1,\lambda_2,\ldots)\).
We claim that
\(\boldsymbol{d}\precsim_1\boldsymbol{\lambda}\), but
\(\boldsymbol{d}\notin\mathcal D(T)\).

Both sequences are strictly positive and strictly decreasing to zero.
Their partial sums satisfy
\[
\sum_{i=1}^{n}\lambda_i=5-\frac{n+5}{2^n},
\qquad
\sum_{i=1}^{n}d_i=5-\frac{2n+5}{2^n}.
\]
Consequently,
\[
\sum_{i=1}^{\infty}\lambda_i
=\sum_{i=1}^{\infty}d_i=5,
\qquad
\sum_{i=1}^{n}(\lambda_i-d_i)=\frac{n}{2^n}>0,
\]
so \(\boldsymbol{d}\prec\boldsymbol{\lambda}\). As in Remark \ref{rct} define
\[
\vartheta_n=
\sup_{k\ge n} \bigg(\sum_{i=1}^{k}d_i-\sum_{i=1}^{k-1}\lambda_i\bigg)_+
= \sup_{k\ge n} \frac{3}{2^k}= \frac{3}{2^n}.
\]
Since
\[
\frac{\vartheta_n}{\lambda_n}=\frac{3}{n+3}\to 0,
\]
we have \(\boldsymbol{d}\precsim_1\boldsymbol{\lambda}\).
On the other hand,
\[
\sum_{n=1}^{\infty}
\frac{\vartheta_n-\vartheta_{n+1}}{\lambda_n}
=
\frac32\sum_{n=1}^{\infty}\frac1{n+3}
=\infty.
\]
Thus, \(\boldsymbol{d}\notin\mathcal D(T)\) by Theorem \ref{kpnew} and Remark \ref{rct}.
\end{ex}

\section*{AI use disclosure}

ChatGPT made a contribution for which any human would be a co-author. Specifically, the initial proof of necessity of the summability condition \eqref{m5} in Theorem \ref{main} was generated with the help of ChatGPT-6 Astra. This includes a key application of the G\'erard-Grellier formula in the co-dimension one compression argument. The use of AI is also acknowledged in drafting the proof of Theorem \ref{thetaTilde} and Example \ref{exam}, and finding minor mathematical glitches, grammar, and language corrections. 

Other than that, the manuscript was conceived and written entirely by the authors. It represents the fruition of a 15-year-old project. The sufficiency of summability condition \eqref{m5} was shown by the second author when he was a postdoc at the University of Missouri from 2011--14. The role of Kaftal-Weiss matrix toward the resolution of the kernel problem was conjectured by the first author. A joint effort showed the equivalence of two conditions in the form of Theorem \ref{thetaTilde}. The final step showing the necessity of summability condition eluded the authors until AI provided an early variant of Lemma \ref{lem:compression}. The authors bear full intellectual responsibility for all mathematical content, proofs, and results.


\begin{thebibliography}{99}

\bibitem{amrs}
J. Antezana, P. Massey, M. Ruiz, D. Stojanoff,
{\it The Schur-Horn theorem for operators and frames with prescribed norms and frame operator},
Illinois J. Math. {\bf 51} (2007), 537--560.

\bibitem{ar}
M. Argerami,
{\it Majorisation and the Carpenter's theorem}, Integral Equations Operator Theory {\bf 82} (2015), 33--49.

\bibitem{am}
M. Argerami, P. Massey,
{\it A Schur-Horn theorem in ${\rm II}\sb 1$ factors}, 
Indiana Univ. Math. J. {\bf 56} (2007), 2051--2059.

\bibitem{am2}
M. Argerami, P. Massey,
{\it Towards the Carpenter's theorem}, Proc. Amer. Math. Soc. {\bf 137} (2009), 3679--3687.

\bibitem{am3}
M. Argerami, P. Massey,
{\it Schur-Horn theorems in II$_\infty$-factors},
Pacific J. of Math, {\bf 261} (2013), 283--310.


\bibitem{ak}
W. Arveson, R. Kadison, 
{\it Diagonals of self-adjoint operators}, Operator theory, operator algebras, and applications, 247--263, Contemp. Math., {\bf 414}, Amer. Math. Soc., Providence, RI, 2006.



\bibitem{rara}
B.~V.~R. Bhat and M.~Ravichandran, \textit{The {S}chur-{H}orn theorem  for operators with finite spectrum},  Proc. Amer. Math. Soc. \textbf{142}  (2014), 3441--3453.




\bibitem{mbjj2}
M.~Bownik, J.~Jasper,
{\it Constructive proof of the Carpenter's theorem},
Canad. Math. Bull. {\bf 57} (2014), 463--476. 


\bibitem{npt}
M.~Bownik, J.~Jasper,
{\it The Schur-Horn theorem for operators with finite spectrum},
Tran. Amer. Math. Soc. {\bf 367} (2015), 5099--5140.

\bibitem{mbjj5}
M.~Bownik, J.~Jasper,
{\it Diagonals of self-adjoint operators with finite spectrum},
 Bull. Polish Acad. Sci. Math. {\bf 63} (2015), 249--260.
 

\bibitem{mbjj7}
M.~Bownik, J.~Jasper,
{\it Diagonals of self-adjoint operators I: compact operators},
J. Funct. Anal. {\bf 289} (2025), no. 5, Paper No. 110939, 78 pp. 

\bibitem{mbjj8}
M.~Bownik, J.~Jasper,
{\it Diagonals of self-adjoint operators II: non-compact operators},
 Math. Ann. {\bf 391} (2025), no. 1, 431--507. 


\bibitem{unbound}
M.~Bownik, J.~Jasper, B.~Siudeja,
{\it The Schur-Horn theorem for unbounded operators with discrete spectrum}, Bull. Lond. Math. Soc.
{\bf 49} (2017), 148--164.

\bibitem{bsz}
M. Bownik, M. Szyszkowski, 
{\it A measurable selector in Kadison's Carpenter's Theorem},
 Canad. J. Math. {\bf 72} (2020), 1505--1528. 







\bibitem{DD}
J. Dancis, C. Davis, 
{\it An interlacing theorem for eigenvalues of selfadjoint operators},
Linear Algebra Appl. {\bf 88/89} (1987), 117--122. 



\bibitem{dfhs}
K.~J. Dykema, J.~Fang, D.~W. Hadwin, and R.~R. Smith,
\textit{The  carpenter and {S}chur-{H}orn problems for masas in finite factors},  Illinois  J. Math. \textbf{56} (2012), \textit{no.~4}, 1313--1329.
%
%
%
%
%
%

\bibitem{gg1}
P. G\'erard, S. Grellier, 
{\it Invariant tori for the cubic Szegö equation},
Invent. Math. {\bf 187} (2012), no. 3, 707--754. 

\bibitem{gg2}
P. G\'erard, S. Grellier, 
{\it Inverse spectral problems for compact Hankel operators},
J. Inst. Math. Jussieu {\bf 13} (2014), no. 2, 273--301. 


\bibitem{gm}
I. C. Gohberg, A. S. Markus, 
{\it Some relations between eigenvalues and matrix elements of linear operators},  Mat. Sb. (N.S.) {\bf 64} (1964), 481--496.

%
%

\bibitem{herr}
D. Herrero, 
{\it The diagonal entries of a Hilbert space operator.} 
Current directions in nonlinear partial differential equations (Provo, UT, 1987).
Rocky Mountain J. Math. {\bf 21} (1991), 857--864. 

\bibitem{horn}
A. Horn,
{\it  Doubly stochastic matrices and the diagonal of a rotation matrix},
Amer. J. Math. {\bf 76} (1954), 620--630.

\bibitem{HJ}
R. Horn, Ch. Johnson,
{\em Matrix analysis}. Cambridge University Press, Cambridge, 1985.

\bibitem{jj}
J. Jasper,
{\it The Schur-Horn theorem for operators with three point spectrum},
J. Funct. Anal. {\bf 265} (2013), 1494--1521. 


\bibitem{k1}
R. Kadison, 
{\it The Pythagorean theorem. I. The finite case},
Proc. Natl. Acad. Sci. USA {\bf 99} (2002), 4178--4184.

\bibitem{k2}
R. Kadison, 
{\it The Pythagorean theorem. II. The infinite discrete case},
Proc. Natl. Acad. Sci. USA {\bf 99} (2002), 5217--5222.


\bibitem{kl}
V. Kaftal, J. Loreaux, {\it Kadison's Pythagorean Theorem and essential codimension},  Integral Equations Operator Theory {\bf 87} (2017), 565--580.

\bibitem{kw0}
V. Kaftal, G. Weiss,
{\it A survey on the interplay between arithmetic mean ideals, traces, lattices of operator ideals, and an infinite Schur-Horn majorization theorem}, Hot topics in operator theory, 101--135, Theta Ser. Adv. Math., 9, Theta, Bucharest, 2008.

\bibitem{kw}
V. Kaftal, G. Weiss,
{\it An infinite dimensional Schur-Horn theorem and majorization theory},  J. Funct. Anal. {\bf 259} (2010), 3115--3162.



\bibitem{ks}
M.~Kennedy and P.~Skoufranis, \textit{The {S}chur-{H}orn problem for  normal operators},  Proc. Lond. Math. Soc. (3) \textbf{111} (2015),  \textit{no.~2}, 354--380.

%

\bibitem{lw}
J.~Loreaux and G.~Weiss, \textit{Majorization and a {S}chur-{H}orn  theorem for positive compact operators, the nonzero kernel case},  J. Funct.  Anal. \textbf{268} (2015), \textit{no.~3}, 703--731. 

%
\bibitem{lw3}
J.~Loreaux and G.~Weiss, 
{\it On diagonals of operators: self-adjoint, normal and other classes}, \#operatortheory27, 193--214,
Theta Ser. Adv. Math., Editura Funda\c tiei Theta, Bucharest, 2020. 
%

\bibitem{mr}
P. Massey, M. Ravichandran, {\it Multivariable Schur-Horn theorems}, Proc. Lond. Math. Soc. {\bf 112} (2016), 206--234.

\bibitem{mt}
V. M\"uller, Y. Tomilov, {\it Diagonals of operators and Blaschke's enigma},
Trans. Amer. Math. Soc. {\bf 372} (2019), no. 5, 3565--3595. 

\bibitem{mt2}
V. M\"uller, Y. Tomilov, {\it In search of convexity: diagonals and numerical ranges},
Bull. Lond. Math. Soc. {\bf 53} (2021), no. 4, 1016--1029. 

\bibitem{mt3}
V. M\"uller, Y. Tomilov, {\it On the interplay between operators, bases, and matrices}, J. Funct. Anal. {\bf 281} (2021), no. 9, Paper No. 109158, 38 pp.

\bibitem{neu}
A. Neumann, 
{\it An infinite-dimensional version of the Schur-Horn convexity theorem},
J. Funct. Anal. {\bf 161} (1999), 418--451.



\bibitem{schur}
I. Schur,
{\it \"Uber eine Klasse von Mittelbildungen mit Anwendungen auf die Determinantentheorie}, 
Sitzungsber. Berl. Math. Ges. {\bf 22} (1923), 9--20.

\bibitem{Sim1995}
B. Simon,
{\it Spectral analysis of rank one perturbations and applications.} Mathematical quantum theory. II. Schrödinger operators (Vancouver, BC, 1993), 109--149,
CRM Proc. Lecture Notes, 8, Amer. Math. Soc., Providence, RI, 1995. 








\end{thebibliography}
\end{document}